\documentclass[11pt,letterpaper,reqno]{amsart}
\usepackage[T1]{fontenc}
\usepackage{lmodern}
\usepackage{amssymb,mathtools}
\usepackage{needspace}
\usepackage{comment}
\usepackage{color}
\usepackage[final]{microtype}
\usepackage[hidelinks,pdfauthor={Ivan Cheltsov, Julius Ross},pdftitle={K-stability of moduli spaces of rank-two bundles over curves}]{hyperref}
\newcommand{\doiref}[1]{\href{https://doi.org/#1}{\textsc{doi}\nobreakspace\nolinkurl{#1}}}
\newcommand{\arxivref}[1]{\href{https://arxiv.org/abs/#1}{arXiv:\nolinkurl{#1}}}
\numberwithin{equation}{section}
\newtheorem{theorem}{Theorem}[section]
\newtheorem{lem}[theorem]{Lemma}
\newtheorem{prop}[theorem]{Proposition}
\newtheorem{cor}[theorem]{Corollary}
\theoremstyle{definition}
\newtheorem{definition}[theorem]{Definition}
\theoremstyle{remark}
\newtheorem{remark}[theorem]{Remark}
\theoremstyle{plain}
\newcommand{\OO}{\mathcal O}
\newcommand{\CC}{\mathbb C}
\newcommand{\PP}{\mathbb P}
\newcommand{\ZZ}{\mathbb Z}
\newcommand{\QQ}{\mathbb Q}
\newcommand{\Pic}{\operatorname{Pic}}
\newcommand{\ch}{\operatorname{ch}}
\newcommand{\tr}{\operatorname{Tr}}
\newcommand{\ord}{\operatorname{ord}}
\newcommand{\Div}{\operatorname{div}}
\newcommand{\J}{\mathcal J}
\newcommand{\Sym}{\operatorname{Sym}}
\newcommand{\End}{\operatorname{End}}
\newcommand{\cD}{\mathcal D}

\title[K-stability of moduli spaces of rank-two bundles]{K-stability of moduli spaces of rank-two bundles over curves}
\author{Ivan Cheltsov}
\address{Ivan Cheltsov\newline\hspace*{\parindent}%
School of Mathematics, University of Edinburgh, Edinburgh EH9 3FD, UK}
\email{I.Cheltsov@ed.ac.uk}
\author{Julius Ross}
\address{Julius Ross\newline\hspace*{\parindent}%
Department of Mathematics, Statistics, and Computer Science,\newline\hspace*{\parindent}%
University of Illinois Chicago, Chicago, IL 60607, USA}
\email{juliusro@uic.edu}
\date{Research draft, 23 December 2026}

\begin{document}
\begin{abstract}
Let $C$ be a smooth complex projective curve of genus at least three and $L$ be a line bundle on $C$ of odd degree.  We prove that the moduli space $X=SU_C(2,L)$ of stable rank-two vector bundles on $C$ with determinant $L$ is K-stable.
\end{abstract}

\maketitle

\section{Introduction}\label{s:intro}

Let $C$ be a smooth projective curve of genus $g\ge 3$ and $L$ be a
line bundle on $C$ of odd degree. We let $X=SU_C(2,L)$ be the moduli space
of semistable rank-two vector bundles on $C$ with determinant isomorphic
to $L$.  Since $L$ has odd degree, a rank-two vector bundle with determinant $L$ is stable if and only if it is semistable, and thus $X$ is a manifold that is known to be Fano.

\begin{theorem}\label{thm:main}
For $g\ge 3$ the moduli space $X=SU_C(2,L)$ is K-stable.
\end{theorem}

The above answers the rank-two odd-degree case of Keller's Question~1.3
\cite{Kel} and of Xu and Zhuang's Problem~9(1) \cite{XZ}.   Using a degeneration argument, Keller \cite[Theorem~1.1]{Kel} proved that $SU_C(2,L)$ is K-stable when $C$ is a general curve and $g\ge 3$.  For $g=2$, Newstead identified the moduli space $SU_C(2,L)$ with a smooth intersection of two quadrics in $\PP^5$ \cite{Ne}, and its K-stability follows from \cite[Corollary~4.17(2)]{Zhu}.

\subsection{Outline of the Proof}
Without loss of generality we may assume that $L$ has degree one.  Set
\[
 h:=g-1,\qquad n:=\dim X=3h\] 
 and
 \[
G:=J(C)[2]:=\{a\in\operatorname{Pic}^0(C):a^{\otimes 2}\cong\mathcal O_C\}.
\]
Then $G$ acts on $X$ by $[E]\mapsto[E\otimes a]$ for $a\in G$.

It is known that $X$ is smooth and projective, its Picard group is generated by the ample theta class $H$, and $-K_X=2H$ \cite{Ra,DN}. We write $kH$ also for the associated line bundle, and call $k$ the \emph{theta level}.

Let $E$ be a prime divisor on a smooth projective birational model
$\mu\colon\widetilde X\to X$. We put $v=\ord_E$ and write
\[
 c_X(v)=\mu(E),\qquad A_X(v)=1+\ord_E(K_{\widetilde X}-\mu^*K_X)
\]
for the center and the log discrepancy of $v$ respectively.
A valuation is considered $G$-invariant if $v(a^*f)=v(f)$ for every
$a\in G$ and $f\in\CC(X)^*$.

Set $V_k=H^0(X,kH)$ and $N_k=\dim V_k$. For a nonzero $s\in V_k$,
let $v(s)$ denote the coefficient of $E$ in the divisor of $\mu^*s$.
Define
\[
 S_{k,H}(v):=\max_{\mathcal B}\frac{1}{kN_k}\sum_{s\in\mathcal B}v(s),
\]
where $\mathcal B$ runs over the bases of $V_k$.
By Blum and Jonsson \cite[Lemmas~3.1, 3.5 and Corollary~3.6]{BJ},
the limit
\[
            S_H(v):=\lim_{k\to\infty}S_{k,H}(v)
\]
exists. Then to prove K-polystability of $X$, it suffices by
\cite[Theorem~2.7 and Proposition~2.8]{ADL} (which build on \cite[Corollary~4.11]{Zhu}), to show that
\begin{equation}\label{eq:target}
            S_H(v)<\frac{1}{2} A_X(v)
\end{equation}
for every $G$-invariant \emph{special} divisorial valuation $v=\ord_E$ over $X$
(see Definition~\ref{def:special-valuation} for the notion of a \emph{special} divisorial valuation).
Since $\operatorname{Aut}(X)$ is finite
\cite{NR75}, K-polystability then implies K-stability.

\begin{center}
*
\end{center}

By a \emph{Prym} we mean a fixed locus $P_a=X^a$ for some nonzero
$a\in G$.   Our proof proceeds by first showing that any $G$-invariant special divisorial valuation has center containing a Prym. 

\begin{prop}[=Corollary~\ref{prop:prym-centre:repeat};  Centers contain Pryms]\label{prop:prym-centre}
The center of every $G$-invariant special divisorial valuation
$v=\ord_E$ over $X$ contains a Prym. That is, there exists a nonzero
$a\in G$ such that
\[
                       P_a\subseteq c_X(v).
\]
\end{prop}

The geometry of Pryms now enters in two ways.  First, we show that for
every Prym $P$, the triple $(X,H,P)$ satisfies the \emph{uniform normal
symbol lifting condition} at every $x\in P$
(Theorem~\ref{p:op}). Roughly speaking, this means that
we can differentiate global sections of $kH$ in any prescribed normal
direction at $x$, to arbitrarily high order, at the cost of increasing
the theta level by a fixed amount $m_0$.  Moreover $m_0$ can be chosen uniformly over $k$ and the order of differentiation $r$.

Second, for each $x\in P$ we consider rational curves
$\ell\colon\PP^1\to X$ of $H$-degree two with both endpoints on $P$,
fixing $\ell(0)=x$ and allowing $\ell(\infty)$ to vary in $P$.
The \emph{spanning curve condition} at $x$ requires that the Zariski
closure of their normal tangent directions at $0$ contain an irreducible
curve spanning $\PP(N_{P/X,x})$. 

These two conditions allow us to apply the following general statement, which upon taking the limit as $k$ tends to infinity yields \eqref{eq:target} and completes the proof:
\begin{theorem}[=Theorem~\ref{thm:normal-directions};  Transversal Criterion for Valuative Stability]\label{thm:normal-directions-intro}
Let $X$ be a smooth complex projective variety, $H$ an ample line bundle
on $X$, and $P\subset X$ a smooth irreducible closed subvariety of
codimension $2h$, where $h\ge1$. Suppose that at a very general point
$x\in P$ the following conditions hold.
\begin{enumerate}
\item[\textup{(i)}] $(X,H,P)$ satisfies the uniform normal symbol lifting condition
at $x$ in the sense of Definition~\ref{def:normal-symbols}.
\item[\textup{(ii)}] $(X,H,P)$ satisfies the spanning curve condition
at $x$ in the sense of Definition~\ref{def:spanning-curve}.
\end{enumerate}
Then there exist a  $0<\delta<1/2$ and a
$k_0\ge1$ such that for every divisorial valuation $w$ over $X$ with
$P\subseteq c_X(w)$ we have
\[
 S_{k,H}(w)\le \bigl(\tfrac12-\delta\bigr)A_X(w)
 \text{ for every }k\ge k_0 .
\]
\end{theorem}

\subsection{Proof Techniques}

\subsubsection{Centers contain Pryms}

To prove Proposition~\ref{prop:prym-centre}, let $v=\ord_E$ be a $G$-invariant special divisorial valuation. Choose an effective $\QQ$-divisor $D\sim_{\QQ}-K_X$ and $0<t<1$ such that $(X,tD)$ is log canonical with unique log canonical place $E$, and
let $B$ be the average of $tD$ over $G$. Since $v$ is $G$-invariant, $E$ remains the unique log canonical place of $(X,B)$, so its non-klt locus is $c_X(v)$.
Let $Z$ be the closed subscheme defined by the multiplier ideal $\J(X,B)$, so $\operatorname{Supp}Z=c_X(v)$. 

Choose a finite $G$-equivariant locally free resolution $\mathcal V^\bullet$ of $\OO_Z$. For $0\ne a\in G$ and $x\in P_a$, put
\begin{equation}\label{eq:introra} r_a:=\sum_i(-1)^i\tr\bigl(a\mid\mathcal V^i_x\bigr),
\end{equation}
where $\mathcal V^i_x$ denotes the fiber of $\mathcal V^i$ at $x$. The involution $a$ splits each $\mathcal V^i|_{P_a}$ into eigenbundles with eigenvalues $\pm 1$ whose ranks are therefore locally constant, and thus constant as $P_a$ is connected.  Each trace in \eqref{eq:introra} is the difference of these ranks, so we deduce $r_a$ is independent of $x$. If $x\notin\operatorname{Supp}Z$, the complex of fibers $\mathcal V^i_x$ is exact, so its alternating sum of traces is zero.
Thus $r_a\ne0$ implies $P_a\subseteq\operatorname{Supp}Z=c_X(v)$.

We then use the geometry of $P_a$, Nadel vanishing and two applications of the holomorphic Lefschetz fixed point formula to show that $r_a\ne0$ for some $0\ne a\in G$.

\subsubsection{Pryms satisfy the uniform normal symbol lifting condition}
Fix $x\in P$. We want to realize any homogeneous polynomial of degree
$r$ on the conormal space $W=N^*_{P/X,x}$ as the normal symbol at $x$
of a differential operator
\[
 D\colon\OO_X(kH)\longrightarrow\OO_X((k+m_0)H)
\]
of order at most $r$. For bounded $r$, the existence of such a $D$ follows easily from Serre vanishing and global generation.  The challenge is to find a single $m_0$ that works for all $r$ and $k\ge1$.

To achieve this we use ideas coming from the theory of Higgs moduli and the Hitchin connection.  We vary $C$ in a versal
family $\mathcal C\to S$ and work on the relative moduli space
$\mathcal X\to S$ with relative theta line bundle $\Theta$.
For a coordinate vector field $u=\partial/\partial t$ on $S$, the heat
operator inducing the Hitchin connection on sections of $\Theta^j$
has the local form
\[
 A_j(u)=\frac{\partial}{\partial t}+B_j,
 \qquad \sigma_2(B_j)=\frac{c}{j+1}Q_u,
\]
where $t$ is one of the local coordinates on $S$, $B_j$ differentiates only along the fibers, $Q_u$ is a quadratic
symbol independent of $j$, and $c\ne0$ is a constant.

Suppose we have constructed a relative differential operator
$D\colon\Theta^k\to\Theta^{k+m_0}$  on $\mathcal X$ of order at most $r$ and consider
\[
 D'=A_{k+m_0}(u)\circ D-D\circ A_k(u).
\]
When we apply $D'$ to a local section $s$, the two terms involving
$D(\partial s/\partial t)$ cancel. The only contribution from
$\partial/\partial t$ comes from differentiating the coefficients of $D$,
so $D'$ still differentiates $s$ only along the fibers. Thus it restricts to a differential operator on $X$. Moreover the symbols satisfy
\[
 \sigma_{r+2}(D')=
 c'Q_u\,\sigma_r(D)
\]
where $c'\neq 0$.  Thus, after rescaling and restricting to $X$, we can multiply the normal
symbol of $D$ by $Q_u|_W$ and realize that product as the normal symbol of a differential operator on $X$ without increasing $m_0$.

The key geometric fact about Pryms is that, as $u$ varies, the quadrics
$Q_u|_W$ have no (non-trivial) common zeros.   It then follows by
elementary commutative algebra that the ability to multiply by these
quadrics suffices to give the full lifting property.

\subsubsection{Pryms satisfy the spanning curve condition}
The spanning curve condition is proved using Hecke curves and is (mostly) standard.  We find Hecke curves that have two points in a given Prym $P$, and give a description of the normal tangent vector to such a curve.  From this description it is easy to see that the spanning curve condition holds.

\subsubsection{The Transversal Criterion for Valuative Stability}
We discuss here the idea behind our proof of Theorem \ref{thm:normal-directions-intro} under simplifying assumptions.   Suppose that $w$ is the valuation associated with the exceptional divisor of the blowup along a Prym $P$.  Then
\[
S_{k,H}(w)=\frac{1}{kN_k}
\sum_{j\geq 1}h^0(X,\mathcal I_P^j(kH)).
\]
In this case $A_X(w) = \operatorname{codim}_X P = 2h$, and so our target is to show $S_{k,H}(w)<h$.  To achieve this we have to bound the dimension of the space of sections $s$ of $kH$ that vanish to order at least $j$ along $P$.  

To this end fix a very general $x\in P$.  The hypotheses of the theorem guarantee a curve $\ell:\mathbb P^1\to X$ of $H$-degree two with $\ell(0)=x$ and $\ell(\infty)\in P$ and non-zero normal derivative.   Thus $\ell^*s \in H^0(\mathbb P^1,\mathcal O(2k))$ and vanishes to order at least $j$ at both $0$ and $\infty$.  So provided $\ell^* s$ is not identically zero along $\mathbb P^1$ we conclude that $j\le k$.  

Note that if we knew this bound held even for sections with $\ell^* s$ identically zero we would get the estimate $S_{k,H}(w)\le 1$ which is much stronger than we need. 

Thus we have some room to weaken the above bound to deal also with the case that $\ell^* s$ may vanish identically, and for such sections we argue using differential operators.  Choose local coordinates around $x$, with $y_1,\ldots,y_{2h}$ being the coordinates normal to $P$, so that the normal tangent direction of \(\ell\) at \(0\) is given by the first coordinate vector.  Suppose for simplicity that the leading normal form of $s$ at $x$ is
\[
  \nu_j(s)(x)=  y_1^a y_2^b.
\]
So the order of vanishing is $j=a+b$.  (Note that in this case if $b>0$ then it is possible that $\ell^*s$ vanishes identically.)

The hypotheses of the theorem tell us there is a differential operator $\mathcal D$ of order $b$ acting on sections of $kH$ whose normal symbol is the symbol of
$$\frac{\partial^b}{\partial y_2^b}.$$
This gives a new section
$\mathcal Ds$ of $(k+m_0)H$, and since $\mathcal D$ is of order $b$ it decreases the order of vanishing along $P$ by at most $b$.   Thus $\mathcal Ds$ vanishes along $P$ to order at least $a$ and $\nu_a(\mathcal Ds)(x)=b!y_1^a$.

Then $\ell^* \mathcal Ds \in H^0(\mathbb P^1, \mathcal O(2(k+m_0)))$ is nonzero and vanishes to order exactly $a$ at $0$ and to order at least $a$ at $\infty$.   Together these imply $a\le k+m_0$.   Now for any $M\ge 1$ we can apply this same argument to the section $s^M$, giving $Ma\le Mk + m_0$ (and here we use crucially that $m_0$ is uniform and thus independent of $M$).  So taking $M$ large we see that in fact we have $a\le k$.  We remark that this is weaker than $j\le k$, but holds even in the case that $\ell^*s$ is identically zero. 

Thus we have seen how these conditions put restrictions on the order of vanishing.   Actually more than the inequality $a\le k$ will be needed, and the full combinatorial argument is more involved.  The reader is referred to \S\ref{s:prym-order} for a more detailed discussion of how it works, and to \S\ref{s:monomial-valuations} for a simplified account that applies to the case of ``monomial valuations''.  The full proof is completed in \S\ref{s:general-valuations}.

\subsection{Relation to previous work}

As mentioned above, Keller \cite[Theorem~1.1]{Kel} proved that $SU_C(2,L)$
is K-stable for a general curve $C$ of genus $g\ge 3$ and any line bundle
$L$ of odd degree.

It is known that slope-polystability of the tangent bundle on a Fano is a necessary condition for K-stability.  Hwang \cite{Hw} proved that the tangent bundle of
$SU_C(2,L)$ is slope stable for every $C$ of genus $g\ge 2$ and every line bundle $L$ of odd degree.  Iyer \cite{Iyer} proved slope stability of the tangent bundle of $SU_C(r,L)$ for $r\ge 3$, every $C$ of genus $g\ge 3$ and $\gcd(r,\deg L)=1$.
More recently, Wang and Wen \cite{WW} independently proved that the tangent sheaf of $SU_C(r,L)$ is slope stable for every
$r\ge 2$, every $g\ge 2$ and every line bundle $L$ on $C$.

For $r\ge 2$, $g\ge 3$ and $\gcd(r,\deg L)=1$, Kuang-Yu
{Wu} \cite{Wu} showed that the canonical extension of the tangent
bundle of $SU_C(r,L)$ is slope semistable, and that it is
slope stable if at least one of $r$ and $g$ is odd.  

Zhuang's criterion \cite[Corollary~4.14]{Zhu} gives
K-polystability if \eqref{eq:target} holds for every $G$-invariant
divisorial valuation. We use the refinement in
\cite[Theorem~2.7 and Proposition~2.8]{ADL}, which allows us to
restrict to $G$-invariant special divisorial valuations.
For finite groups $G$, the reduction of K-polystability to the
$G$-equivariant case was already known. For smooth Fano varieties this follows from the criterion of Datar and Sz\'ekelyhidi \cite[Theorem~1]{DS} for the existence of a K\"ahler--Einstein metric and Berman's theorem \cite[Theorem~1.1]{Ber}. Liu and Zhu
\cite[Theorem~1.1]{LZ} prove this reduction for log Fano pairs.

A general method for estimating vanishing orders by twisted differential operators is developed in \cite[\S2]{ELN}. Two features of the method we use here have particularly close precedents. Lozovanu uses a twist
independent of the order of differentiation on abelian varieties
\cite[proof of Theorem~4.5 in the preprint]{Lo}. Fulger and Lozovanu use differentiation
of the first nonvanishing jet to decrease a valuation coordinate at
a very general point \cite[Proposition~4.14 and proof of Theorem~4.17]{FL}.

For comparison with the estimate in Theorem~\ref{thm:normal-directions}, Fujita
\cite[Theorem~11.15 and Corollary~11.16]{Fu} gives a related bound
for the barycenter associated to an admissible flag.

\subsection{Methodology}
The proof was discovered by the authors with the assistance of ChatGPT 6.3 Astra.  The authors have verified all the arguments and rewritten the paper entirely with further help from ChatGPT.

\subsection{Acknowledgements}
The first author is supported by the Simons Collabotation Grant \emph{Simons Collaboration Grant: Moduli of Varieties.} The second author acknowledges support from a Simons Travel Grant, and acknowledges OpenAI for access to the ChatGPT for Academic Researchers program.

\section{Pryms in the centers of special valuations}\label{s:fixed}

\subsection{Application of Nadel vanishing}\label{par:nadel}

The following is a standard consequence of Nadel vanishing, cf.~\cite[Corollary~6.6]{DK}.
We include the short proof for completeness.

\begin{prop}\label{thm:nadel}
Let $X$ be a smooth complex projective Fano variety equipped with an action
of a finite group $G$. Let $B$ be a $G$-invariant effective $\QQ$-divisor
on $X$ such that $-K_X-B$ is ample. Suppose that $(X,B)$ is not klt,
and let $Z\subset X$ be the closed subscheme defined by the multiplier
ideal $\mathcal I_Z=\J(X,B)$. 

Then for every $b\in G$ we have
\[
     \chi_b(\OO_Z):=\sum_{i\ge0}(-1)^i
       \tr\bigl(b\mid H^i(Z,\OO_Z)\bigr)=1.
\]
\end{prop}

\begin{proof}
Since $-K_X-B$ is ample, Nadel vanishing \cite{Na}, applied in the form
of \cite[Theorem~2.4]{Laz} with integral divisor $-K_X$, gives
\[
                 H^i(X,\J(X,B))=0\text{ for } i>0.
\]
The support of $Z$ is the non-klt locus of $(X,B)$, so $Z$ is nonempty, so it follows that
$H^0(X,\J(X,B))=0$ as well.

The group $G$ preserves $\J(X,B)$ because formation of the multiplier
ideal commutes with isomorphisms of pairs. The exact sequence
\[
      0\longrightarrow\J(X,B)\longrightarrow\OO_X
        \longrightarrow\OO_Z\longrightarrow0
\]
therefore induces $G$-equivariant isomorphisms
\[
       H^i(X,\OO_X)\xrightarrow{\ \sim\ } H^i(Z,\OO_Z)
       \qquad(i\ge0).
\]
Since $X$ is Fano, Kodaira vanishing gives $H^i(X,\OO_X)=0$ for $i>0$ and the result follows.
\end{proof}

\subsection{Pryms}

We return to $X=SU_C(2,L)$ with the action of $G=J(C)[2]$ by tensor product.
For $0\ne a\in G$, recall that the Prym variety is the fixed locus
\[
      P_a=X^a=\{[E]\in X\mid E\otimes a\simeq E\}.
\]

In \S\ref{par:fixed-proof} we will prove the following:
\begin{prop}\label{prop:fixed}
Let $Z\subset X$ be a $G$-invariant closed subscheme such that
$\chi_b(\OO_Z)=1$ for every $b\in G$.
Then there exists a nonzero $a\in G$ such that
\[
       P_a\subseteq\operatorname{Supp}Z.
\]
\end{prop}

For its application, we need the following characterization of special valuations, due to
Zhuang \cite[Theorem~2.30]{LXZ} (see also \cite[Definition~2.5(3)]{ADL}).

\begin{definition}\label{def:special-valuation}
A divisorial valuation $v=\ord_E$
is said to be \emph{special} 
if there exist an effective $\QQ$-divisor
$D\sim_{\QQ}-K_X$ and a number $0<t<1$ such that
\[
       A_X(w)-t\,w(D)\ge 0
       \text{ for every divisorial valuation $w$ over $X$,}
\]
with equality precisely when $w=v$ up to positive rescaling. In other words, $(X,tD)$ is log
canonical and $E$ is its unique log canonical place. In particular,
$t=A_X(v)/v(D)$ is rational.
\end{definition}

\begin{cor}\label{prop:prym-centre:repeat}
The center of every $G$-invariant special divisorial valuation
$v=\ord_E$ over $X$ contains a Prym. That is, there exists a nonzero
$a\in G$ such that
\[
                       P_a\subseteq c_X(v).
\]
\end{cor}

\begin{proof}
Let $v=\ord_E$ be a $G$-invariant special divisorial valuation over $X$.
Choose $D$ and $t$ as in Definition~\ref{def:special-valuation} and set
\[
                  B:=\frac{t}{|G|}\sum_{b\in G}b^*D .
\]
For each $b\in G$, the unique log canonical place of $(X,tb^*D)$
is again $E$, since $v$ is $G$-invariant. Thus for every divisorial
valuation $w$ over $X$ we have
\[
   A_X(w)-w(B)
       =\frac{1}{|G|}\sum_{b\in G}\bigl(A_X(w)-t\,w(b^*D)\bigr)
       \ge 0,
\]
and equality still holds precisely when $w=v$ up to positive rescaling. Thus $(X,B)$ is log
canonical with unique log canonical place $E$, so its non-klt locus
is $c_X(v)$. So for the subscheme $Z$ defined by $\mathcal I_Z=\J(X,B)$
we have
\[
 \operatorname{Supp}Z=\operatorname{Supp}(\OO_X/\mathcal I_Z)=c_X(v).
\]

The divisor $B$ is effective and $G$-invariant, and
$-K_X-B\sim_{\QQ}(1-t)(-K_X)$ is ample. By
Proposition~\ref{thm:nadel}, we have $\chi_b(\OO_Z)=1$ for every $b\in G$.
Proposition~\ref{prop:fixed}
therefore gives a nonzero $a\in G$ such that
$P_a\subseteq\operatorname{Supp}Z=c_X(v)$.
\end{proof}

\subsection{Preliminaries on Prym varieties and the Weil pairing}\label{par:prym-action}
We collect here some standard facts concerning Prym varieties and their realization as fixed loci in the moduli space of stable bundles.
For background on Prym varieties we refer the reader to \cite{Fa,BL}; we include some of the proofs for the convenience of the reader and to fix notation.

Identifying $G=J(C)[2]\simeq H^1(C,\mathbb F_2)$ via the Kummer sequence gives the \emph{Weil pairing} $e\colon G\times G\to\mathbb F_2$ defined by
\[
      e(a,b)=\int_C a\cup b.
\]
This pairing is nondegenerate and alternating.%


Fix $0\ne a\in G$ and let $\pi\colon D_a\to C$ be the associated connected
\'etale double cover, with involution $\sigma$. We have
$\pi_*\OO_{D_a}=\OO_C\oplus a$ and $g(D_a)=2g-1=2h+1$.
For a line bundle $F$ on $D_a$, its \emph{norm} is the line bundle on $C$
defined by
\[
 \mathrm{Nm}(F):=\det(\pi_*F)\otimes\det(\pi_*\OO_{D_a})^{-1}.
\]
Equivalently, if $F\simeq\OO_{D_a}(A)$ for a divisor $A$ on $D_a$, then
$\mathrm{Nm}(F)\simeq\OO_C(\pi_*A)$. For our double cover the formulas in
\cite[Proposition~3.1(i), p.~4, and Lemma~3.4, pp.~6--7]{NR} specialize to
\[
 \det(\pi_*F)=\mathrm{Nm}(F)\otimes a,\qquad
 \deg(\pi_*F)=\deg F.
\]
Since $\deg L=1$ and $a^{\otimes 2}\simeq\OO_C$, the condition
$\det(\pi_*F)\simeq L$ is equivalent to $F$ belonging to the norm fiber
\[
 \mathcal N_a:=\{F\in\Pic^1(D_a)\mid \mathrm{Nm}(F)=L\otimes a\}.
\]
The following two lemmas specialize results of Narasimhan and Ramanan.

\begin{lem}[Pushforward description]\label{l:prym-pushforward}
For every $F\in\mathcal N_a$, the bundle $\pi_*F$ is stable and
$[\pi_*F]\in P_a$. Every point of $P_a$ arises in this way. For
$F,F'\in\mathcal N_a$ we have
\[
       \pi_*F'\simeq\pi_*F
       \quad\Longleftrightarrow\quad
       F'\simeq F\ \text{or}\ F'\simeq\sigma^*F.
\]
\end{lem}
\begin{proof}
See \cite[Propositions~3.1(iv) and~3.3, pp.~5--6]{NR}, or \cite[Proposition~5.2(i) and Remark~5.3]{AM} and \cite[Lemma~2.1]{BP}.
\end{proof}

\begin{lem}[The fixed locus as a Prym variety]\label{l:prym-geometry}
The norm fiber $\mathcal N_a$ has two connected components, interchanged
by $\sigma^*$. The map $F\mapsto[\pi_*F]$ restricts to an isomorphism
from either component onto $P_a$. In particular, $P_a$ is smooth,
connected and irreducible of dimension $h=g-1$. Each component of
$\mathcal N_a$ is a translate of the Prym variety
\[
 K:=\operatorname{Prym}(D_a/C)=
 \ker\bigl(\mathrm{Nm}\colon J(D_a)\to J(C)\bigr)^0.
\]
Choosing a point $[\pi_* F_0]\in P_a$ thus identifies $P_a$ with $K$, making $P_a$ into an abelian variety isomorphic to $K$ with group law
\[[\pi_* F_1]+[\pi_* F_2] : = [\pi_*(F_1\otimes F_2\otimes F_0^{-1})]\]
where $F_1,F_2$ belong to the same component as $F_0$.
\end{lem}
\begin{proof}
See \cite[Lemma~3.4, Proposition~3.5, Corollary~3.6 and
Remark~3.7, pp.~6--8]{NR}.
Alternatively see \cite[Proposition~5.2(ii) and Remark~5.4]{AM}
and \cite[proof of Proposition~2.1, (2.1a) and~(2.1c)]{Be}.
\end{proof}

The following result is also classical (see, for example, \cite{Mu,AM,HT}).
We sketch a proof for the convenience of the reader.

\begin{lem}[Translations and inversion]\label{l:prym-action}
Choose a component of $\mathcal N_a$ and an origin to identify $P_a$
with $K$ as in Lemma~\ref{l:prym-geometry}. Write
$$a^\perp:=\{b\in G\mid e(a,b)=0\}$$ and $$P_a[2]:=\{x\in P_a\mid 2x=0\}.$$
\begin{enumerate}
\item The subgroup $a^\perp$ acts on $P_a$ by translations. Sending each
element to its translation vector induces an isomorphism
\[
                      a^\perp/\langle a\rangle\simeq P_a[2].
\]
\item If $e(a,b)=1$, then $P_a\cap P_b$ is nonempty. Taking any point
of this intersection as the origin of $P_a$, the action of $b$ becomes
$x\mapsto -x$ and $P_a\cap P_b=P_a[2]$.
\end{enumerate}
\end{lem}

\begin{proof}
By the projection formula, tensoring $\pi_*F$ by $b\in G$ corresponds
to tensoring $F$ by $\pi^*b$. In 
\cite[equations~(9) and~(10)]{AM} it is shown that $\pi^*b\in K$ if and only
if $e(a,b)=0$. Thus each $b\in a^\perp$ acts on $P_a$ by the translation
$x\mapsto x+\pi^*b$. By \cite[\S3, Lemma and Corollary~1, pp.~332--333]{Mu},
pullback induces an isomorphism $a^\perp/\langle a\rangle\simeq K[2]$.

If $e(a,b)=1$, tensoring by $\pi^*b$ interchanges the two components
of $\mathcal N_a$. To return to the chosen component we apply $\sigma^*$,
which acts on $K$ by inversion \cite[Remark~5.4]{AM}. Thus $b$ acts
on $P_a$ by $x\mapsto t-x$ for some $t\in K$. Its fixed locus
$P_a\cap P_b$ consists of the solutions of $2x=t$, which exist since
multiplication by two on $K$ is surjective. With any such solution as the
origin, $b$ acts by inversion and $P_a\cap P_b=P_a[2]$.
\end{proof}

The next  result identifies the normal spaces that we will use in Sections~3 and~4 (see \cite[Lemmas~4.8 and~4.9, p.~12]{NR} and \cite[\S3, equations~(3.5)--(3.9) and Lemma~3.3]{BP}).

\begin{lem}\label{l:normal}
Let $0\ne a\in G$, $P=P_a$ and $x=[E]\in P$, where $E=\pi_*F$.
Put $R_F=F^{-1}\otimes\sigma^*F$. With respect to the splitting
\[
 \pi^*E\simeq F\oplus\sigma^*F,
\]
the subbundles of traceless diagonal and off-diagonal endomorphisms
of $\pi^*E$ descend to the first and second summands, respectively, of
\[
 \End_0 E\simeq a\oplus\pi_*R_F.
\]
The induced decomposition of the tangent space is
\[
 T_xX=H^1(C,\End_0 E)\simeq H^1(C,a)\oplus H^1(D_a,R_F).
\]
The first summand is the $(+1)$-eigenspace of $a$ and equals $T_xP$.
The second is the $(-1)$-eigenspace and identifies with $N_{P/X,x}$.
\end{lem}

\begin{proof}
By \cite[Lemma~2.1(ii), p.~2]{NR}, the deck involution exchanges the
two summands in the splitting of $\pi^*\pi_*F$ obtained by base change.
It therefore acts by $-1$ on traceless diagonal matrices, which
descend to $a$. It exchanges the two off-diagonal entries, which lie
in $R_F$ and $\sigma^*R_F$ and descend together to $\pi_*R_F$.

After trivializing $\pi^*a$, we may choose the isomorphism
$E\simeq E\otimes a$ so that its pullback acts as $1\oplus(-1)$ in the
above splitting \cite[Lemma~2.3(ii), p.~3]{NR}
(see also \cite[Remark~5.1]{AM}). Conjugation therefore fixes
the diagonal part and negates the off-diagonal part. Taking $H^1$ and
using the finiteness of $\pi$ gives the two eigenspaces on $T_xX$.
Since $P$ is the smooth fixed locus of $a$, the $(+1)$-eigenspace
is $T_xP$ and the $(-1)$-eigenspace maps isomorphically onto $N_{P/X,x}$.
\end{proof}

Our last preliminary result can be found in \cite[proof of Proposition~9.1]{AM} (see also \cite{NR,Be}). It identifies the Lefschetz denominator for the action of $a$.

\begin{prop}
\label{prop:prym-denominator}
Let $0\ne a\in G$, $P=P_a$. Write $\theta$ for the
principal polarization class of the Prym. Then in $H^*(P,\QQ)$ we have
\[
 c_1(H|_P)=4\theta \text{ and }
 \ch\left(\bigoplus_{j=0}^{2h}\bigwedge^j N_{P/X}^*\right)
       =4^h\exp(-4\theta).
\]
\end{prop}

\begin{proof}
Let $\Theta$ be the restriction to $P$ of the principal polarization
class of $J(D_a)$. Then $\Theta=2\theta$ by
\cite[Remark~4.17, p.~15]{NR}.
\cite[proof of Proposition~9.1, equations~(20) and~(21)]{AM} gives
$c_1(H|_P)=2\Theta$, so $c_1(H|_P)=4\theta$.

By Lemma~\ref{l:normal}, $a$ acts on $\bigwedge^j N^*_{P/X}$ by $(-1)^j$,
which cancels the sign in the alternating sum. In rank two the second displayed quantity is computed in
\cite[equation~(4.1) and Proposition~4.2, p.~9]{NR} to be
\[
 2^{2(g-1)}\exp(-2\Theta)=4^h\exp(-4\theta).
\]
\end{proof}

\subsection{Proof of Proposition~\ref{prop:fixed}}\label{par:fixed-proof}

\begin{proof}
Choose a finite $G$-equivariant locally free resolution $\mathcal V^\bullet$
of $\OO_Z$ (the existence of such a resolution is proved in
\cite[\S2.7]{BBM}).
For $a\ne0$ and $x\in P_a$, put
\[
 r_a:=\sum_i(-1)^i\tr(a\mid\mathcal V^i_x),
\]
where $\mathcal V^i_x$ denotes the fiber of $\mathcal V^i$ over $x$.
Since $a$ is an involution, the projectors $(1\pm a)/2$ split each
$\mathcal V^i|_{P_a}$ into two eigenbundles. Their ranks are constant
because $P_a$ is connected by Lemma~\ref{l:prym-geometry}. Each trace is the difference of these ranks,
so $r_a$ is independent of $x$.

If $x\notin\operatorname{Supp}Z$, then the resolution is an exact complex
of vector bundles in a neighborhood of $x$. Hence the induced complex of
fibers at $x$ is exact, and the alternating sum of traces is zero (since the trace is additive in short exact sequences of representations).  We conclude that
\[
             r_a\ne0\quad\Longrightarrow\quad
                       P_a\subset\operatorname{Supp}Z .
\]

Now fix $b,b'\in G$ with $e(b,b')=1$, and put
\[
 P=P_b,\qquad T=\langle b,b'\rangle^\perp,\qquad
 \Gamma=T\oplus\langle b'\rangle.
\]
Choose a point of $P_b\cap P_{b'}$ as the origin of $P$, so $P$ is now an additive group.  By Lemma~\ref{l:prym-action}, $b'$ acts on $P$ by inversion $b'\cdot x = -x$.
Moreover, the action of $T$ on $P$ is by translations, and the map
sending each element of $T$ to its translation vector induces an
isomorphism $T\simeq P[2]$.
In particular $$|\Gamma|=2|T| = 2|P[2]| = 2\cdot4^h.$$

Let $\mathcal V^i_\pm$ be the two $b$-eigenbundles of
$\mathcal V^i|_P$. Since $\Gamma$ commutes with $b$, we obtain a
$\Gamma$-equivariant virtual bundle on $P$,
\[
 \mathcal E:=\sum_i(-1)^i(\mathcal V^i_+-\mathcal V^i_-).
\]

\noindent {\bf Claim:} There is a $\Gamma$-linearized line bundle $M$ on $P$ with $c_1(M)=4\theta$.
\begin{proof}
Let $m_2\colon P\to P$ denote multiplication by two, and $\iota:P\to P$ be $\iota(x) = -x$.
Choose a symmetric line bundle $J$ (by which we mean $\iota^*J$ is isomorphic to  $J$) representing the principal
polarization of $P$.  We then linearize $J$ under inversion (i.e. choose an involution of the total space of $J$ that lifts $\iota$ and acts linearly on the fibers). Then the line bundle
$$M:=m_2^*J$$ is $\Gamma$-linearized, since $m_2$ is unchanged by
translations in $T$ and commutes with inversion. Since $m_2^*\theta=4\theta$ we are done.
\end{proof}

Applying the holomorphic Lefschetz formula \cite[Theorem~(4.6)]{AS}
to the action of $b$ on each $\mathcal V^i$, and using
Proposition~\ref{prop:prym-denominator}, we obtain
\begin{align}
1 &= \chi_b(\OO_Z) =\sum_i(-1)^i\chi_b(X,\mathcal V^i)= \sum_i(-1)^i \int_P
\frac{\operatorname{ch}(\mathcal V^i_+)
-\operatorname{ch}(\mathcal V^i_-)}
{4^h\exp(-4\theta)}.
\end{align}
Thus
\[ 1=4^{-h}\int_P\ch(\mathcal E)\exp(4\theta)
   =4^{-h}\chi(P,\mathcal E\otimes M)\]
where the last line uses Riemann--Roch.

The key observation is that the equivariant Euler characteristic
\[
 W:=\chi^\Gamma(P,\mathcal E\otimes M):=\sum_j(-1)^j H^j(P,\mathcal E\otimes M)
\]
is a virtual $\Gamma$-representation. (Here the notation uses the  convention that $H^j(P,-)$ is applied
term by term to the expression defining $\mathcal E$, with the result
interpreted as a virtual $\Gamma$-representation.) Its dimension is the ordinary Euler characteristic $\dim W = \chi(P,\mathcal E\otimes M) = 4^h$
and thus we have
$$\dim W = \frac{1}{2}|\Gamma|.$$

The \emph{multiplicity} of the trivial representation in $W$ is defined to be
\[
 \dim W^\Gamma:=\frac{1}{|\Gamma|}
 \sum_{\gamma\in\Gamma}\tr(\gamma\mid W).
\]
This is an integer even for a virtual representation, since for
$W=W^+-W^-$ it equals $\dim (W^+)^\Gamma-\dim (W^-)^\Gamma$
(see \cite[\S2.3 and \S9.1]{Ser}).

By the Lefschetz fixed point theorem again, any element of $\Gamma$ acting freely on $P$ has zero trace on $W$.  In particular this applies to any $0\neq c\in T$, i.e. $\tr(c\mid W)=0$ for $0\neq c\in T$.  Then we can compute
\begin{align*}
\dim W^\Gamma
&=\frac{1}{|\Gamma|}\sum_{\gamma\in\Gamma}\tr(\gamma\mid W)\\
&=\frac{1}{|\Gamma|}\sum_{c\in T}\tr(c\mid W) + \frac{1}{|\Gamma|}\sum_{c\in T}\tr(c+b'\mid W)\\
&=\frac{1}{|\Gamma|}\tr(0 \mid W) + \frac{1}{|\Gamma|}\sum_{c\in T}\tr(c+b'\mid W)\\
&=\frac12+\frac{1}{|\Gamma|}\sum_{c\in T}\tr(c+b'\mid W)
\end{align*}
since $\tr(0\mid W) = \dim W$ as $0$ acts as the identity.   Now $\dim W^{\Gamma}\in \mathbb Z$, and so we must have \(\tr(b'+c\mid W)\ne0\) for some \(c\in T\).

Identifying $T$ with $P[2]$, we see that $b'+c$ acts on $P$ by
$x\mapsto c-x$. Its fixed points are the finitely many solutions of
$2x=c$. At each such point the differential is $-I$, so the
Lefschetz denominator is $\det(I-(-I))=2^h$. Thus the
Lefschetz fixed point formula on $P$ gives
\[
 0\ne\tr(b'+c\mid W)
 =\frac{1}{2^h}\sum_{2x=c}
 \tr(b'+c\mid\mathcal E_x)\tr(b'+c\mid M_x).
\]
In particular, $\tr(b'+c\mid\mathcal E_x)\ne0$ for some such $x$.
Since $x\in P_b$, both $b$ and $b'+c$ fix $x$. On the two
$b$-eigenspaces of $\mathcal V^i_x$, the element $b$ acts by $+1$
and $-1$ respectively. Since $b'+c$ commutes with $b$, it
preserves these eigenspaces. Thus for each $i$ we have
\[
 \tr(b+b'+c\mid\mathcal V^i_x)
 =\tr(b'+c\mid\mathcal V^i_{+,x})
 -\tr(b'+c\mid\mathcal V^i_{-,x}).
\]
Hence, by the definition of $\mathcal E$,
\[
 0\ne\tr(b'+c\mid\mathcal E_x)
 =\sum_i(-1)^i\tr(b+b'+c\mid\mathcal V^i_x)
 =r_{b+b'+c}.
\]
Putting $a=b+b'+c$, we have $e(b,a)=1$ since $c\in T$, so $a\ne0$.
As $r_a\ne0$, we conclude that $P_a\subseteq\operatorname{Supp}Z$.
\end{proof}

\begin{remark}\label{rmk:manyPryms}
The proof of Proposition~\ref{prop:fixed} shows more, namely that for every
$b,b'\in G$ with $e(b,b')=1$, there exists $a\in G$ such that
\[
       e(b,a)=e(b',a)=1
       \qquad\text{and}\qquad P_a\subseteq\operatorname{Supp}Z.
\]
Using this it can be shown that $\operatorname{Supp}Z$ contains at least $2g+1$ distinct Pryms.
\end{remark}

\section{Differential operators normal to Pryms}

Let $X$ be a smooth complex projective manifold, $H$ an ample line
bundle on $X$, and $P\subset X$ a smooth closed subvariety.  We write
\[
 \cD^r_{k,m}:=\mathcal{D}\!\mathit{iff}^{\le r}_{X/\CC}
 \bigl(\OO_X(kH),\OO_X((k+m)H)\bigr)
\]
for the sheaf of differential operators of order at most $r$ from
sections of $\OO_X(kH)$ to sections of $\OO_X((k+m)H)$.

At a point $x\in P$, the quotient $T_xX\to N_{P/X,x}$
induces a projection
\begin{equation}\label{eq:normalpartprojection}
 \Sym^r T_xX\otimes\OO_X(mH)|_x
     \stackrel{\pi^{\perp}}{\longrightarrow} \Sym^r N_{P/X,x}\otimes\OO_X(mH)|_x .
\end{equation}

\begin{definition}\label{def:normal-part}
Let $D$ be a local section of $\cD^r_{k,m}$ near $x$, and write
$\sigma_r(D)$ for its order-$r$ symbol. We define the \emph{normal part
of the symbol of $D$ at $x$} to be
\[
 \sigma_r(D)^{P,\perp}_x:=\pi^{\perp}\bigl(\sigma_r(D)_x\bigr)
 \in\Sym^r N_{P/X,x}\otimes\OO_X(mH)|_x.
\]
\end{definition}

\begin{definition}\label{def:normal-symbols}
We say that $(X,H,P)$ satisfies the \emph{uniform normal symbol lifting condition}
at $x\in P$ if there is a positive integer $m_0$ such that for
every $k\ge1$ and every $r\ge0$ the map
\[
 \begin{aligned}
 H^0(X,\cD^r_{k,m_0}) &\longrightarrow \Sym^r N_{P/X,x}\otimes\OO_X(m_0H)|_x\\
 D &\longmapsto \sigma_r(D)^{P,\perp}_x
 \end{aligned}
\]
is surjective.
\end{definition}

We now return to $X=SU_C(2,L)$ with its theta class $H$.

\begin{theorem}\label{p:op}
For every $0\ne a\in G$ the triple $(X,H,P_a)$ satisfies the
uniform normal symbol lifting condition at each $x\in P_a$.
\end{theorem}

The only property of the Prym we need for this theorem is that its
conormal spaces contain no nonzero nilpotent Higgs fields. Recall that
Serre duality and the trace pairing identify the cotangent space at
$x=[E]$ with the space of traceless Higgs fields on $E$,
\[
 T_x^*X=H^0(C,\End_0 E\otimes K_C).
\]
By the Cayley--Hamilton theorem, in rank two such
a $\Phi\in T_x^*X$ is nilpotent if and only if $\tr(\Phi^2)=0$.

\begin{prop}\label{thm:conormal-symbols}
Let $X=SU_C(2,L)$, let $H$ be the ample generator of $\Pic(X)$, and
let $P\subset X$ be a smooth subvariety. Suppose that at $x\in P$
the conormal space $N^*_{P/X,x}$ contains no nonzero nilpotent Higgs
fields. Then $(X,H,P)$ satisfies the uniform normal symbol lifting
condition at $x$.
\end{prop}

\begin{proof}[Proof of Theorem \ref{p:op}]
Let $x=[E]=[\pi_*F]$ be a point in $P_a$. All we have to do is show that $N^*_{P_a/X,x}$ contains no nonzero nilpotent Higgs fields, and then the result we want follows from
Proposition~\ref{thm:conormal-symbols}.

Put $R_F:=F^{-1}\otimes\sigma^*F$.
By dualizing the decomposition in Lemma~\ref{l:normal}, we see that
the conormal space
\[
 N^*_{P_a/X,x}\subset T_x^*X=H^0(C,\End_0 E\otimes K_C)
\]
is the $(-1)$-eigenspace of the involution induced by tensoring with $a$.
Thus in the splitting $\pi^*E=F\oplus\sigma^*F$ a conormal Higgs
field $\Phi$ is off-diagonal.  Since the deck involution interchanges the
two summands, we have
\[
 \pi^*\Phi=\begin{pmatrix}0&s\\ \sigma^*s&0\end{pmatrix},
 \qquad s\in H^0(D_a,K_{D_a}\otimes R_F^{-1}).
\]
It follows that $\pi^*\tr(\Phi^2)=2s\,\sigma^*s$. Since $D_a$ is
integral, this vanishes only when $s=0$, so if $\Phi$ is nilpotent then $\Phi=0$.

\end{proof}

\subsection{Quadrics on the conormal space}
We work towards the proof of Proposition~\ref{thm:conormal-symbols}.  Put $W=N^*_{P/X,x}$. Recall that an order-$r$ symbol at $x$ is an element of
\[
 \Sym^r T_xX\otimes\OO_X(mH)|_x.
\]
After trivializing $\OO_X(mH)$ at $x$, we may regard such a symbol as
a homogeneous polynomial of degree $r$ on $T_x^*X$. Taking its normal
part amounts to restricting this polynomial to $W\subset T_x^*X$.

Any $v\in H^1(C,T_C)=H^0(C,K_C^2)^*$ induces a global section
$$q_v\in H^0(X,\Sym^2 T_X),$$ defined by 
\begin{equation}\label{eq:traceformula}
 q_v(x)(\Phi)=\langle v,\tr(\Phi^2)\rangle,\quad x=[E]\in X, 
 \Phi\in T^*_{[E]}X=H^0(C,\End_0 E\otimes K_C).
\end{equation}
By the hypothesis of
Proposition~\ref{thm:conormal-symbols}, for every nonzero $\Phi\in N^*_{P/X,x}$ there exists a $v$ such that $q_v(x)(\Phi) \neq 0$.

Set $d:=\dim W$ and $R:=\Sym W^*$. The quadrics define
a base point free linear system on $\PP(W)$, so $d$ general members
$q_{v_1}|_W,\ldots,q_{v_d}|_W$ have no common projective zero.
They therefore form a homogeneous system of parameters in the
polynomial ring $R$, hence a regular sequence. The quotient has
Hilbert series $(1-t^2)^d/(1-t)^d=(1+t)^d$. Thus
\begin{equation}\label{eq:conormal-quadrics}
 R_r=\sum_{i=1}^d (q_{v_i}|_W)R_{r-2}\text{ for } r>d.
\end{equation}
To prove our desired lifting of symbols, it therefore suffices
to be able to prescribe normal symbols in degrees at most $d$ and to realize
multiplication by each $q_v$ on symbols.

\subsection{Constructing differential operators of higher order}
Choose a smooth versal family of curves $\mathcal C\to S$ with fiber
$C$ over $o\in S$. After passing to an affine \'etale neighborhood
of $o$ we assume $S$ is affine and may extend $L$ to a line bundle on $\mathcal C$ and take
the relative moduli space
\[
 p\colon\mathcal X\longrightarrow S
\]
of stable rank-two bundles with this fixed relative determinant.
Write $\Theta$ for the relative theta line bundle, so that
$\mathcal X_o=X$ and $\Theta|_X=\OO_X(H)$. 

Let $u$ be a vector field on $S$ and let $\kappa(u)$ be its
Kodaira--Spencer class for the family of curves. Write $Q_u$ for
the relative quadratic symbol given fiberwise by the trace formula \eqref{eq:traceformula}
above with $v=\kappa(u)_s$. Explicitly, for $s\in S$,
\[
 Q_u([E])(\Phi):=\bigl\langle \kappa(u)_s,\tr(\Phi^2)\bigr\rangle,
 \text{ for } [E]\in\mathcal X_s,\Phi\in T^*_{[E]}\mathcal X_s.
\]
By versality, for every $v\in H^1(C,T_C)$ there is a vector field $u$
on $S$ such that $v=\kappa(u)_o$. Thus every $q_v$ on $X$ arises
as the restriction of some $Q_u$ to the fiber over $o$.

A \emph{heat operator} $A_j$ on $\Theta^j$ is an
$\mathcal O_S$-linear assignment $u\mapsto A_j(u)$ sending each local
vector field $u$ on $S$ to a differential operator of order at most two
on $\Theta^j$ satisfying
\[
 [A_j(u),p^*f]=p^*(u(f))
\]
for every local function $f$ on $S$ \cite[Definition~5.3]{Ou}.

By \cite[Definition~8.1 and Theorem~11.6]{Ou}, for each $j\ge1$
there exists a projective heat operator on $\Theta^j$. Since $S$ is
affine, we may lift it to a heat operator $A_j$ defined over all of $S$.
Its quadratic symbol is
\begin{equation}\label{eq:heat-symbol}
 \sigma_2(A_j(u))=\frac{c}{j+1}Q_u,
\end{equation}
where $c$ is a nonzero constant independent of $j$.   (We will not need it, but up to a constant $Q_u$ is the \emph{Hitchin symbol} and this heat operator induces the
Hitchin connection for fixed determinant.   Here we have specialized \cite{Ou} to the case of bundles of rank two whose determinant has odd degree.)

Now suppose $D\colon\Theta^k\to\Theta^{k+m}$ is a relative differential
operator of order at most $r$ for some $k,m>0$. Consider
\[
 D'=A_{k+m}(u)\circ D-D\circ A_k(u).
\]
Since $D$ commutes with functions pulled back from $S$, we have
\[
 [D',p^*f]=p^*(u(f))D-Dp^*(u(f))=0.
\]
Thus $D'$ is again a relative operator from $\Theta^k$ to $\Theta^{k+m}$.
In particular, since $D'$ is a relative differential operator, it restricts
to a differential operator on each fiber of $p$, and taking the order-$(r+2)$
symbols commutes with this restriction.
Moreover, $D'$ has order at most $r+2$, and multiplicativity of principal symbols
gives
\begin{equation}\label{eq:raise-symbol}
 \sigma_{r+2}(D')=
 c\left(\frac{1}{k+m+1}-\frac{1}{k+1}\right)Q_u\,\sigma_r(D).
\end{equation}
Thus, after rescaling $D'$ and restricting to $X$, we obtain a differential operator with symbol $q_{\kappa(u)_o} \sigma_r(D|_X)$.

\begin{proof}[Proof of Proposition~\ref{thm:conormal-symbols}]
By relative Serre vanishing and relative global generation, we can choose
$m_0>0$ so that for $0\le i\le d$ the sheaves
\[
 \mathcal F_i=\Sym^i T_{\mathcal X/S}\otimes\Theta^{m_0}
\]
are generated by global sections and $H^1(\mathcal X,\mathcal F_i)=0$
(here we use that $S$ is affine).

Fix $k\ge1$ and let $\mathcal D^i$ denote the sheaf of relative
differential operators of order at most $i$ from $\Theta^k$ to
$\Theta^{k+m_0}$. We have $\mathcal D^0=\mathcal F_0$ and exact sequences
\[
 0\longrightarrow\mathcal D^{i-1}\longrightarrow\mathcal D^i
 \xrightarrow{\ \sigma_i\ }\mathcal F_i\longrightarrow0
 \text{ for } 1\le i\le d.
\]
Induction gives $H^1(\mathcal X,\mathcal D^i)=0$ for $0\le i\le d$
and shows that 
\begin{equation} H^0({\mathcal X},\mathcal D^i)\xrightarrow{\sigma_i} H^0({\mathcal X},\mathcal F_i)\label{eq:lifting}
\end{equation}
is surjective (i.e.\ every global section of $\mathcal F_i$ lifts to a
relative operator). Observe that with this setup $m_0$ has been chosen so \eqref{eq:lifting} holds for all $k$.

Now trivialize $\Theta^{m_0}$ at $x$. For all $k$ and $0\le r\le d$, global generation of
$\mathcal F_r$ and \eqref{eq:lifting} allow us to realize any element of
$\Sym^r T_xX$ as the degree-$r$ symbol at $x$ of a relative differential
operator $D\colon\Theta^k\to\Theta^{k+m_0}$ of order at most $r$.
In particular, we can realize any element of $R_r$ as the normal part
of such a symbol.

This settles the case $d=0$. For $d>0$ and $r>d$, write the
desired normal symbol as a sum of products
as in \eqref{eq:conormal-quadrics}. By induction on $r$ we can realize each
factor of degree $r-2$ by a relative operator over a neighborhood of
$o$. Applying \eqref{eq:raise-symbol} with $m=m_0$ and a vector field
lifting $v_i$, then rescaling and summing, gives the desired normal
symbol in degree $r$. Restricting the resulting relative operator to
$X$ proves the proposition.
\end{proof}

\section{Hecke curves with two endpoints on a Prym}\label{s:hecke}

\begin{definition}\label{def:normal-tangent-direction}
Let $X$ be a smooth complex projective manifold, $H$ an ample line
bundle on $X$, and $P\subset X$ a smooth closed subvariety. Fix a
point $x\in P$ and consider morphisms $\ell\colon\PP^1\to X$ with
\[
 \ell(0)=x,\qquad \ell(\infty)\in P,\qquad \deg\ell^*H=2.
\]
Whenever the composite
\[
 T_0\PP^1\xrightarrow{d\ell_0}T_xX\longrightarrow N_{P/X,x}
\]
is nonzero, its image is a line in $N_{P/X,x}$. We call the
corresponding point of $\PP(N_{P/X,x})$ the \emph{normal tangent
direction} of $\ell$ at $0$.
\end{definition}

\begin{definition}\label{def:spanning-curve}
We say that $(X,H,P)$ satisfies the \emph{spanning curve condition
at $x$} if the Zariski closure of these normal tangent directions
contains an irreducible curve $\Gamma_x$ whose linear span is all of
$\PP(N_{P/X,x})$.
\end{definition}

\begin{theorem}\label{thm:prym-spanning-curve}
Let $X=SU_C(2,L)$, let $H$ be the ample generator of $\Pic(X)$,
and let $P=P_a$ for some $0\ne a\in G$. Then $(X,H,P)$ satisfies
the spanning curve condition at every $x\in P$.
\end{theorem}

\subsection{Hecke curves}
We recall next the definition of a Hecke curve in $SU_C(2,L)$.   Fix a point $c\in C$ and a stable rank-two bundle $B$ on $C$ with $\det B=L(-c)$.
For each line $\lambda\subset B_c$, let $E_\lambda$ be the
elementary modification of $B$ defined by
\[
  E_\lambda:=\ker\left(B(c)\longrightarrow (B_c/\lambda)\otimes T_cC\right).
\]
Here we use the canonical identification $B(c)/B\simeq B_c\otimes T_cC$
and regard vector spaces at $c$ as skyscraper sheaves supported at $c$.
Thus $E_\lambda$ fits into the short exact sequence
\[
  0\longrightarrow B\longrightarrow E_\lambda
  \longrightarrow \lambda\otimes T_cC\longrightarrow 0.
\]

By the standard Hecke construction of Narasimhan and Ramanan
\cite[\S5]{NRH} (see also \cite[\S2.1, Theorem~2.3(1)]{Ki}),
each $E_\lambda$ is stable with determinant $L$, and the resulting morphism
\[
  \ell\colon\PP(B_c)\simeq\PP^1\longrightarrow X,\qquad
  \lambda\longmapsto [E_\lambda]
\]
is an embedding of $H$-degree two.
Its image is called the \emph{Hecke curve} associated to $B$ and $c$.

\subsection{Hecke curves meeting Pryms}
We now construct Hecke curves that meet a Prym $P=P_a$ twice.   Let $\pi:D_a\to C$ be the
double cover defined by $a\in G$. By Lemma~\ref{l:prym-pushforward},
any $[E]\in P$ can be written as $[E]=[\pi_*F]$ for a line bundle
$F\in\mathcal N_a$ on $D_a$. Choose a general $y\in D_a$ and put
$c=\pi(y)$. Then $E_c=F_y\oplus F_{\sigma y}$. Projecting onto the
first summand gives the exact sequence
\[
  0\longrightarrow B:=\pi_*(F(-y))\longrightarrow E
  \longrightarrow \CC_c\longrightarrow 0.
\]
Thus $\det B=L(-c)$ and $\deg B=0$. We claim that $B$ is stable.
Indeed, a line subbundle $A\subset B$ of nonnegative degree would give
a nonzero map $\pi^*A\to F(-y)$. Since the target has
degree zero, this map would be an isomorphism. Invariance of $F(-y)$
under $\sigma^*$ would then imply
\[
       F\otimes(\sigma^*F)^{-1}\simeq\OO_{D_a}(y-\sigma y).
\]
The map $y\mapsto\OO_{D_a}(y-\sigma y)$ is nonconstant. Its pullback
on translation-invariant differentials of the Jacobian is $1-\sigma^*$
on $H^0(D_a,K_{D_a})$, which acts by two on the $h$-dimensional
anti-invariant subspace. Thus the displayed equality fails for general $y$.

The two sheets over $c$ give two distinguished lines in
\[
  B_c=F(-y)_y\oplus F(-y)_{\sigma y}.
\]
Allowing a simple pole in the first summand restores the point $y$
removed from $F$, while allowing a pole in the second adds $\sigma y$
instead. Thus the Hecke curve associated to $B$ and $c$ passes through
\[
  [\pi_*F]\qquad\text{and}\qquad [\pi_*(F(\sigma y-y))].
\]
Both points lie in $P$ since $\sigma y-y$ has trivial norm.
They are distinct for general $y$. Indeed, as we have just seen,
$\OO_{D_a}(\sigma y-y)$ varies nontrivially with $y$, so for general
$y$ the line bundle $F(\sigma y-y)$ is isomorphic to neither $F$ nor
$\sigma^*F$. 

\subsection{Normal tangent directions of Hecke curves}\label{par:hecke-tangents}

As we will see, the tangent to the Hecke curve at $[E]$
is represented by a simple pole at $c$ in an off-diagonal entry of
$\End_0 E$ and under the decomposition of Lemma~\ref{l:normal} this corresponds to a simple pole at $y$ in $R_F$.

Choose a component of the norm fiber $\mathcal N_a$ as in
Lemma~\ref{l:prym-geometry}. For $x'=[E]\in P$ write $E=\pi_*F$
with $F$ in this component and put $R_F=F^{-1}\otimes\sigma^*F$.
Recall from Lemma~\ref{l:normal} that the diagonal and
off-diagonal parts of the traceless endomorphisms with respect to the
splitting $\pi^*E=F\oplus\sigma^*F$ give a decomposition
\[
  \End_0 E=a\oplus\pi_*R_F.
\]
Thus
\[
  T_{x'}X=H^1(C,a)\oplus H^1(D_a,R_F),
\]
where the first summand is tangent to $P$ and the second is the normal space $N_{x'}$ to $P$ at $x'$. By Serre duality,
\[
  N_{x'}=H^1(D_a,R_F)=H^0(D_a,K_{D_a}\otimes R_F^{-1})^*.
\]
(Observe that since $R_F$ is nontrivial of degree zero and $D_a$ has genus $2g-1=2h+1$ we have $\dim N_{x'}=2h$ as expected.) For $y\in D_a$, evaluation
at $y$ in a local frame of $K_{D_a}\otimes R_F^{-1}$ defines a vector
$\xi_y\in N_{x'}$, well defined up to a nonzero scalar.
\begin{lem}[Normal tangent direction of a Hecke curve]\label{l:hecke-tangent}
Let $x'=[\pi_*F]\in P$ and let $y\in D_a$ be general. Let
$\ell_y\colon\PP^1\to X$ be the Hecke curve associated to
$B=\pi_*(F(-y))$ and $c=\pi(y)$, with $0$ corresponding to the
modification that restores $y$. Then $\ell_y(0)=x'$ and the normal
tangent direction of $\ell_y$ at $0$ is $[\xi_y]\in\PP(N_{x'})$.
\end{lem}

\begin{proof}
We adapt the local calculation of \cite[proof of Proposition~11, pp.~183--184]{Hw} to the decomposition
of Lemma~\ref{l:normal}.

Choose a small disc $U$ about $c$ with
coordinate $z$ vanishing at $c$. Trivializing $F$ on the two sheets
of $\pi^{-1}(U)$ through $y$ and $\sigma y$ gives a frame $e_1,e_2$
of $E$ on $U$. Since $F(-y)$ imposes vanishing only on the first
sheet, we have
\[
 E|_U=\OO_U e_1\oplus\OO_U e_2,\qquad
 B|_U=\OO_U(ze_1)\oplus\OO_U e_2.
\]
The classes of $ze_1$ and $e_2$ form a basis of $B_c$. In the
corresponding affine coordinate $t$ on $\PP(B_c)$, the line $\lambda_t$
is spanned by the class of $ze_1+t e_2$. To allow a simple pole in
this direction we adjoin $(ze_1+t e_2)/z$ to $B$. Thus $E_t=E_{\lambda_t}$
has frame $\bigl(e_1+(t/z)e_2,e_2\bigr)$. At $t=0$ we recover $E|_U$.  Since the Hecke modification only changes the bundle at $c$ we deduce $\ell_y(0)=x'$.

Now away from $c$ all the $E_t$ are canonically identified with $E$.
On the punctured disc the change of frame and its derivative are
\[
 g_t=\begin{pmatrix}1&0\\ t/z&1\end{pmatrix},
 \qquad
 \delta g_0:=\left.\frac{d g_t}{dt}\right|_{t=0}
 =\begin{pmatrix}0&0\\ 1/z&0\end{pmatrix}.
\]
Since $g_0$ is the identity, the first-order change in the gluing
is the \v{C}ech cocycle $\delta g_0$. Its class in $H^1(C,\End_0 E)$
represents the tangent to $\ell_y$ at $0$, up to sign.

By Lemma~\ref{l:normal} this tangent lies entirely in the normal
summand $H^1(D_a,R_F)$, since $\delta g_0$ is off-diagonal.

We now wish to identify explicitly the element of
\[
 H^1(D_a,R_F)=H^0(D_a,K_{D_a}\otimes R_F^{-1})^*
\]
represented by the cocycle $\delta g_0$.  To this end recall that $R_F=F^{-1}\otimes\sigma^*F$, so that
\[
 (R_F)_y=\operatorname{Hom}(F_y,F_{\sigma y}),\qquad
 (R_F)_{\sigma y}=\operatorname{Hom}(F_{\sigma y},F_y).
\]
Since $E_c=F_y\oplus F_{\sigma y}$, we see that the lower-left entry
of an off-diagonal endomorphism of $E_c$ belongs to $(R_F)_y$, whereas
the upper-right entry belongs to $(R_F)_{\sigma y}$.

More generally, using our chosen local frames, the identification of
the off-diagonal endomorphisms with $\pi_*R_F$ is given locally by
\[
 \begin{pmatrix}0&u(z)\\ v(z)&0\end{pmatrix}
 \longleftrightarrow
 \begin{cases}
 v(z)&\text{on the sheet containing }y,\\
 u(z)&\text{on the sheet containing }\sigma y.
 \end{cases}
\]
In particular, our cocycle
\[
 \delta g_0=\begin{pmatrix}0&0\\ 1/z&0\end{pmatrix}
\]
corresponds to the class in $H^1(D_a,R_F)$ represented by a simple
pole $1/z$ at $y$ and no pole at $\sigma y$.

It remains to identify this class under Serre duality. Let
\[
 s\in H^0(D_a,K_{D_a}\otimes R_F^{-1})
\]
and write $s=f(z)\,dz$ in the dual local frame near $y$. By the
residue description of Serre duality, the pairing of our class with
$s$ is
\[
 \operatorname{Res}_y\left(\frac{f(z)}{z}\,dz\right)=f(0).
\]
But this is precisely evaluation of $s$ at $y$ in our chosen frame.
Thus the tangent vector to the Hecke curve at $0$ is, up to a nonzero
scalar, the evaluation functional $\xi_y$, and so its normal
tangent direction is $[\xi_y]\in\PP(N_{x'})$.
\end{proof}
\begin{proof}[Proof of Theorem~\ref{thm:prym-spanning-curve}]
Fix $x'=[\pi_*F]\in P$. For general $y\in D_a$, parameterize the
Hecke curve $\ell_y$ so that
\[
  \ell_y(0)=x',\qquad \ell_y(\infty)=[\pi_*(F(\sigma y-y))]\in P.
\]
By Lemma~\ref{l:hecke-tangent}, as $y$ varies over a dense open subset
of $D_a$, the normal tangent directions of these curves at $0$ are
given by the rational map
\[
  D_a\dashrightarrow\PP(N_{x'}),\qquad y\longmapsto[\xi_y],
\]
defined by the complete linear system $|K_{D_a}\otimes R_F^{-1}|$.
It is standard that the image of a rational map defined by a complete
linear system spans the ambient projective space. Indeed, otherwise
the image would be contained in a hyperplane defined by some nonzero
\[
  s\in N_{x'}^*=H^0(D_a,K_{D_a}\otimes R_F^{-1}).
\]
But then $\xi_y(s)=0$ for general $y\in D_a$, forcing $s=0$, a contradiction.

In particular the map is nonconstant as $\dim \mathbb P(N_{x'}) = 2h-1\ge 3$.   So the closure of its image is the required irreducible curve $\Gamma_{x'}$.
\end{proof}

\section{The Transversal Criterion for Valuative Stability}\label{s:count}

Let $X$ be a smooth complex projective variety of dimension $n$, $H$ an ample line bundle
on $X$, and $P\subset X$ a smooth irreducible closed subvariety of codimension $2h$, where $h\ge 1$. Write $N=N_{P/X}$.
\begin{theorem}\label{thm:normal-directions}
 Suppose that for a very general $x\in P$ we have
\begin{enumerate}
\item[\textup{(i)}] $(X,H,P)$ satisfies the uniform normal symbol lifting condition
at $x$ (cf. Definition~\ref{def:normal-symbols}).
\item[\textup{(ii)}] $(X,H,P)$ satisfies the spanning curve condition
at $x$ (cf. Definition~\ref{def:spanning-curve}).
\end{enumerate}
Then there exist a  $0<\delta<1/2$ and a
$k_0\ge1$ such that for every divisorial valuation $w$ over $X$ with
$P\subseteq c_X(w)$ we have
\[
 S_{k,H}(w)\le \bigl(\tfrac12-\delta\bigr)A_X(w)
 \text{ for every }k\ge k_0 .
\]
\end{theorem}

\subsection{A simple case}\label{s:prym-order}

We first illustrate the argument in the case where $w=\ord_P$ is the
valuation of the exceptional divisor of the blowup of $X$ along $P$.  Other than the following definition, the contents of this section are not used in the sequel.

\begin{definition}
For $k\ge1$ and $j\ge0$, reduction modulo $\mathcal I_P^{j+1}$ induces
the linear map
\[
  \nu_j\colon H^0(X,\mathcal I_P^j(kH))
  \longrightarrow H^0(P,\Sym^j N^*\otimes\OO_P(kH)),
\]
where we use $\mathcal I_P^j/\mathcal I_P^{j+1}\simeq\Sym^j N^*$.
We call $\nu_j(s)$ the \emph{degree-$j$ normal form} of $s$ along $P$.
When $j=\ord_P(s)$, this is the \emph{leading normal form} of $s$ and then $\nu_j(s)$ is not identically zero.
\end{definition}

In this case it suffices to bound the order of vanishing of each
individual section. In particular, we are free to choose the point
of $P$ and the normal directions separately for each section.

\begin{prop}\label{prop:prym-order}
Under the hypotheses of Theorem~\ref{thm:normal-directions}, every
nonzero $s\in H^0(X,kH)$ satisfies $$\ord_P(s)\le \frac{\operatorname{codim}(P)}{2}k.$$
Consequently,
\[
 S_H(\ord_P)\le \frac{n}{n+1}h<h=\frac12 A_X(\ord_P).
\]
\end{prop}

\begin{proof}
  Put $p=\dim P$, $n=p+2h$, $V_k=H^0(X,kH)$ and $N_k=\dim V_k$. Let $0\ne s\in V_k$ and set $j=\ord_P(s)$. Choose a very general point $x\in P$ satisfying
\textup{(i)} and \textup{(ii)} such that $\nu_j(s)(x)\ne0$.  Put $V=N_x$ and
choose a local frame of $H$ at $x$. In this frame,
$F:=\nu_j(s)(x)$ is a nonzero homogeneous polynomial in $\Sym^j V^*$.

By \textup{(ii)}, the closure of the normal tangent directions contains
an irreducible curve $\Gamma_x$ spanning $\PP(V)=\PP^{2h-1}$.
This spanning condition implies a general point of $\PP(V)$ lies in the
linear span of $h$ points of $\Gamma_x$. Indeed, the tangent lines
at $h$ general points of $\Gamma_x$ span $\PP(V)$, by the elementary
projection argument in \S\ref{s:normal-coordinates} below. Thus the
addition map from the product of $h$ copies of the affine cone over
$\Gamma_x$ to $V$ has surjective differential at a general point,
and hence is dominant.

It follows that we can choose normal tangent vectors
$\xi_1,\ldots,\xi_h$ of curves as in Definition~\ref{def:normal-tangent-direction}
such that the polynomial
\[
 Q(t_1,\ldots,t_h)=F(t_1\xi_1+\cdots+t_h\xi_h)
\]
is nonzero. Indeed, if $Q$ vanished identically for every such choice,
then by taking closures it would do so for all $\xi_i$ in the cone
over $\Gamma_x$, contradicting dominance.

Choose a monomial $t_1^{a_1}\cdots t_h^{a_h}$ with nonzero coefficient $c_{a_1,\ldots,a_h}$
in $Q$ (so $\sum_i a_i =j$).   We claim that $$a_i\le k+m_0$$
for each $i$, where $m_0$ is the fixed twist in \textup{(i)} at $x$.

By symmetry it suffices to consider $a_1$. Put $r=j-a_1$. Then by homogeneity,
\begin{equation}\label{eq:nonvanishing}
 \bigl(\partial_{\xi_2}^{a_2}\cdots\partial_{\xi_h}^{a_h}F\bigr)(\xi_1)
 =a_2!\cdots a_h!\,c_{a_1,\ldots,a_h}\ne0.
\end{equation}
By \textup{(i)} there is a global differential operator
\[
 D\colon\OO_X(kH)\longrightarrow\OO_X((k+m_0)H)
\]
of order at most $r$ whose normal symbol at $x$ is the same as the symbol of
$\partial_{\xi_2}^{a_2}\cdots\partial_{\xi_h}^{a_h}$ in this frame.  Then $Ds$ vanishes along $P$ to order at least $j-r=a_1$.
Only terms with $r$ normal derivatives can contribute in normal
degree $a_1$, so
\[
  \nu_{a_1}(Ds)(x)=\partial_{\xi_2}^{a_2}\cdots\partial_{\xi_h}^{a_h}F.
\]

Let $\ell\colon\PP^1\to X$ be a curve from (ii) giving the direction $[\xi_1]$. As $\deg\ell^*H=2$ we have $\ell^*(Ds)\in H^0(\mathbb P^1,\mathcal O(2m_0+2k))$.  The nonvanishing \eqref{eq:nonvanishing} shows that $\ell^*(Ds)$  is not identically zero.  On the other hand $\ell^*(Ds)$ vanishes to order at least $a_1$ at both $0$ and $\infty$, from which we obtain
\[
 2a_1\le 2(k+m_0).
\]

So we have $a_i\le k+m_0$ for each $i=1,\ldots,h$, and thus summing over $i$ gives $j\le h(k+m_0)$.

We now apply this argument to the power $s^M$ for $M\ge 1$ at the same point $x$.  Note that the twist $m_0$ is independent of
both the level and the order of differentiation, so we deduce
\[
 Mj\le h(Mk+m_0) \text{ for all } M\ge 1.
\]
Dividing by $M$ and letting $M\to\infty$ gives
$j\le hk$ which proves the first claim of the proposition.

Thus the maximal asymptotic order of vanishing satisfies
\[
 T_H(\ord_P):=\sup_{\substack{k\ge1\\0\ne s\in V_k}}
                 \frac{\ord_P(s)}{k}\le h.
\]
Finally the result of Blum and Jonsson \cite[Proposition~3.11]{BJ} gives
\[
 S_H(\ord_P)\le\frac{n}{n+1}T_H(\ord_P)
 \le\frac{n}{n+1}h<h.
\]
Since $P$ is smooth of codimension $2h$, we have $A_X(\ord_P)=2h$, which completes the proof.
\end{proof}

\subsection{The Key Estimate}\label{s:local}

   Write $p=\dim P$,
$V_k=H^0(X,kH)$ and $N_k=\dim V_k$. We will work at a single point
$x\in P$, with one system of local coordinates
\[
             y_1,\ldots,y_{2h},\quad z_1,\ldots,z_p
\]
in which $P$ is given by $y=0$.  We refer to the $y_i$ as the \emph{normal variables} and the $z_i$
as the \emph{tangential variables}. Accordingly, we call $y^\alpha$ a \emph{normal
monomial} and $z^\beta$ a \emph{tangential monomial.}

The point $x$ and these coordinates will be chosen to have additional properties in \S\ref{s:monomial-proof}. Fix a local frame of $H$ around $x$, which allows us to expand sections of $kH$ in Taylor series at $x$.

Fix now a monomial order, by which we mean a well-order preserved by
multiplication by any monomial. 

\begin{definition}
For $0\ne s\in V_k$, the
\emph{initial monomial} of $s$, denoted by $\operatorname{in}(s)$,
is the least monomial occurring with nonzero coefficient in the
Taylor expansion of $s$ at $x$. If $\operatorname{in}(s)=y^\alpha z^\beta$
and its coefficient is $c$, we call $cy^\alpha z^\beta$ the
\emph{initial term} of $s$. We use the same terminology for power
series in $(y,z)$.
\end{definition}

Now put
\[
 A_k=\{(\alpha,\beta):\operatorname{in}(s)=y^\alpha z^\beta
                         \text{ for some }0\ne s\in V_k\}.
\]

Given a divisorial valuation $w$, the idea of our proof is to pick a basis that computes $S_{k,H}(w)$ and then count the exponents that appear in the initial monomials of the elements of this basis.  The key estimate we will need is the following:

\begin{prop}[Key estimate]\label{prop:monomial-estimate}
Under the hypotheses of Theorem~\ref{thm:normal-directions}, there
exist a point $x\in P$, local coordinates $(y,z)$ as above, a monomial
order, a $0<\delta<1/2$ and an integer $k_0\ge1$
such that for every $k\ge k_0$ we have
\[
 \frac{1}{N_k}\sum_{(\alpha,\beta)\in A_k}\alpha_i
 \le \left(\frac12-\delta\right)k
 \text{ for } 1\le i\le 2h.
\]
\end{prop}

\subsection{Monomial Valuations}\label{s:monomial-valuations}
To motivate the key estimate in Proposition~\ref{prop:monomial-estimate}, we show how it implies Theorem~\ref{thm:normal-directions} in the special case of \emph{monomial valuations}.  The content of this section will not be used elsewhere.

Suppose $w$ is a divisorial valuation with $P\subseteq c_X(w)$.
We say that $w$ is \emph{monomial} with respect to the chosen
coordinates $(y,z)$ if, for every nonzero $f\in\OO_{X,x}$ with
Taylor expansion
\[
 f=\sum_{\alpha,\beta}c_{\alpha,\beta}y^\alpha z^\beta,
\]
we have
\[
 w(f)=\min_{c_{\alpha,\beta}\ne0}
 \{w(y^\alpha z^\beta)\}.
\]

Since each $z_i$ is nonzero at the generic point of $P$, it is a
unit at the generic point of $c_X(w)$, so $w(z_i)=0$. Thus, writing
\[
 a_i:=w(y_i)\text{ for }1\le i\le 2h \text{ and } a:=(a_1,\ldots,a_{2h}),
\]
the monomial condition says that
\[
 w(f)=\min_{c_{\alpha,\beta}\ne0} a\cdot\alpha
 =\min_{c_{\alpha,\beta}\ne0} \sum_{i=1}^{2h}a_i\alpha_i.
\]


We always take $k$ large enough so $N_k>0$.  The following explains why our key estimate is sufficient in this setting.

\noindent {\bf Claim: }Assume  $w$ is a monomial valuation with respect to $(y,z)$. If for some $0<\delta<1/2$ we have
\begin{equation}\label{eq:maincounting}
 \frac{1}{N_k}\sum_{(\alpha,\beta)\in A_k}\alpha_i
       \le \left(\frac12-\delta\right)k
       \qquad(1\le i\le 2h),
\end{equation}
then
\[
        S_{k,H}(w)\le\left(\frac12-\delta\right)A_X(w).
\]

Observe that this claim gives the conclusion of Theorem~\ref{thm:normal-directions} for monomial valuations.  To prove it, use Lemma~\ref{l:adapted-basis} below to choose a basis
$\mathcal B=\{s_{\alpha,\beta}:(\alpha,\beta)\in A_k\}$ of $V_k$
adapted to the vanishing filtration of $w$ and indexed so that
\[
 \operatorname{in}(s_{\alpha,\beta})=y^\alpha z^\beta.
\]
Thus $y^\alpha z^\beta$ is the least monomial in the expansion of
$s_{\alpha,\beta}$ with respect to our chosen monomial order.
Since $w$ is assumed to be monomial in these coordinates, 
\[
       w(s_{\alpha,\beta})\le w(y^\alpha z^\beta)
                    =\sum_{i=1}^{2h}a_i\alpha_i.
\]
Summing over sections in this basis, we obtain
\[
\begin{aligned}
 S_{k,H}(w)
   &=\frac{1}{kN_k}\sum_{(\alpha,\beta)\in A_k}w(s_{\alpha,\beta})\\
   &\le\frac1k\sum_{i=1}^{2h} a_i
       \left(\frac{1}{N_k}\sum_{(\alpha,\beta)\in A_k}\alpha_i\right)
    \le\left(\frac12-\delta\right)\sum_{i=1}^{2h}a_i,
\end{aligned}
\]
where the last inequality uses \eqref{eq:maincounting} and $a_i\ge0$.

Finally, the coordinate divisors $D_i=\{y_i=0\}$ have simple
normal crossings near $x$. Thus $(X,\sum_i D_i)$ is log canonical
there, hence also at the generic point of $c_X(w)$ since
$x\in P\subseteq c_X(w)$. It follows that
\[
      \sum_{i=1}^{2h}a_i=w\Bigl(\sum_i D_i\Bigr)\le A_X(w),
\]
proving the claim.

\subsection{Geometric properties of the initial monomials}\label{s:monomial-proof}

Our proof of Proposition~\ref{prop:monomial-estimate} proceeds in two stages.
In this section we use the hypotheses made on $(X,H,P)$ to establish four properties
of the sets $A_k$. In \S\ref{s:lattice-counting} we prove the key estimate from these with a purely combinatorial argument.

Recall that the pairs $(\alpha,\beta)$ in $A_k$ record the exponents of the
initial monomial $y^\alpha z^\beta$ of a section of $kH$. Define
\[
\begin{aligned}
 B_k&:=\{\beta:(\alpha,\beta)\in A_k\text{ for some }\alpha\},\\
 \widehat A_k&=\{(\gamma,\beta):0\le\gamma\le\alpha
                  \text{ for some }(\alpha,\beta)\in A_k\},
\end{aligned}
\]
(here inequalities between
multi-indices are to be understood componentwise).    Thus $B_k$ records the distinct tangential monomials, while
$\widehat A_k$ is the downward closure of $A_k$ in the normal
variables. 

\begin{prop}[Geometric properties of the initial monomials]\label{prop:geometric-exponents}
Under the hypotheses of Theorem~\ref{thm:normal-directions}, we can
choose a point $x\in P$, local coordinates $(y,z)$ and a monomial
order such that the following hold.
\begin{enumerate}
\item[\textup{(1)}] For every $k\ge1$ and $(\alpha,\beta)\in A_k$,
\[
        \alpha_{2j-1}+\alpha_{2j}\le k\qquad j=1,\ldots,h.
\]
\item[\textup{(2)}] There is an integer $m_0\ge1$ such that
$\widehat A_k\subseteq A_{k+m_0}$ for every $k\ge1$.
\item[\textup{(3)}] We have $|A_k|\sim Ck^n$ for some $C>0$.
\item[\textup{(4)}] We have $|B_k|=O(k^p)$, where $p=\dim P$.
\end{enumerate}
\end{prop}

\begin{remark}
The curves in \textup{(ii)} and the differential operators in
\textup{(i)} will give the triangle bound \textup{(1)}. The differential operators
will also give \textup{(2)}, since they allow us to decrease any number of normal
exponents at a fixed cost to the theta level. The two growth estimates come by counting sections on $X$ and on $P$ respectively.
\end{remark}

\subsubsection{Setup for the Proof}\label{s:normal-coordinates}

To set up the proof, we first choose a point $x\in P$ satisfying a certain constant rank condition.

For every
$k\ge1$ and $j\ge0$ consider the map of vector bundles on $P$
\begin{equation}\label{eq:normal-evaluation}
 H^0(X,\mathcal I_P^j(kH))\otimes\OO_P
 \longrightarrow \Sym^j N^*\otimes\OO_P(kH)
\end{equation}
whose fiber at $x\in P$ sends $s$ to $\nu_j(s)(x)$. Each map
has constant rank on a dense open subset of $P$.   We can thus choose a very general point $x$ lying in all these open sets and
satisfying both hypotheses of Theorem~\ref{thm:normal-directions}.

For each $(k,j)$ the image of \eqref{eq:normal-evaluation} is then a
subbundle near $x$, on a neighborhood which may depend on $(k,j)$.
We will use this neighborhood when a leading normal form of a section vanishes at $x$.

Fix $m_0$ as in Definition~\ref{def:normal-symbols}, which we recall means that for every $k\ge1$ and $r\ge0$ the map
\[
 \begin{aligned}
 H^0(X,\cD^r_{k,m_0}) &\longrightarrow \Sym^r N_x\otimes\OO_X(m_0H)|_x\\
 D &\longmapsto \sigma_r(D)^{P,\perp}_x
 \end{aligned}
\]
is surjective.

Put $V=N_x$. By \textup{(ii)} the closure of the normal tangent
directions contains an irreducible curve $\Gamma_x$ spanning $\PP(V)$.
Let $\eta \colon T\to\Gamma_x$
be its normalization. Since $\Gamma_x$ spans $\PP(V)$,
restriction of linear forms identifies $W=V^*$ with a $2h$-dimensional
subspace of $H^0(T,\eta^*\OO_{\PP(V)}(1))$. Choose $h$ general points
of $T$. Near the $i$th point, choose a local parameter $s$ vanishing
there and a local frame of $\eta^*\OO_{\PP(V)}(1)$. Evaluation of the
sections in $W$ gives a local lift of $\eta$ to $V$ with expansion
\[
                    \xi_i(s)=p_i+s q_i+O(s^2).
\]

\begin{lem}
The vectors $p_1,q_1,\ldots,p_h,q_h$ form a basis of $V$.
\end{lem}
\begin{proof}
The tangent line to $\Gamma_x$ at $[p_i]$ is
$\PP(\operatorname{Span}\{p_i,q_i\})$. Thus it suffices to show that
the tangent lines to $\Gamma_x$ at $h$ general points span $\PP(V)$.

Suppose we have chosen $k<h$ general points whose tangent lines span
a projective linear subspace $\Lambda$ of dimension $2k-1$. Consider
the linear projection
\[
 \pi_\Lambda\colon\PP(V)\dashrightarrow\PP^{2h-2k-1}
\]
from $\Lambda$. Since $\Gamma_x$ spans $\PP(V)$, its image under this
projection spans the target, which has positive dimension. Thus the
restriction of $\pi_\Lambda$ to $\Gamma_x$ is nonconstant and has
nonzero differential at a general point $p\in\Gamma_x$. Equivalently,
the tangent line to $\Gamma_x$ at $p$ does not meet $\Lambda$.

Consequently, adjoining this tangent line increases the dimension of
the span by two. Starting with a single tangent line and proceeding
inductively, we obtain a linear span of dimension
$1+2(h-1)=2h-1$, as required.
\end{proof}

Next we choose coordinates 
\[
          y_1,\ldots,y_{2h},\ z_1,\ldots,z_p
\]
for $X$ at $x$ such that $P$ is cut out by $y=0$ and the conormal covectors
$dy_1,\ldots,dy_{2h}$ at $x$ form the basis of $V^*$ dual to
$p_1,q_1,\ldots,p_h,q_h$. We can make these choices because both $X$
and $P$ are smooth. (If $\dim P=0$, there are no coordinates $z_i$.)
We also fix a local frame of $H$ at $x$ once and for all.

We pair $y_{2i-1}$ with $y_{2i}$, corresponding to $p_i$ and $q_i$.
For a monomial $y^\alpha z^\beta$, put
\[
  |\alpha|_{\mathrm{odd}}:=\sum_{i=1}^h\alpha_{2i-1},
  \qquad
  |\alpha|_{\mathrm{even}}:=\sum_{i=1}^h\alpha_{2i}.
\]
To each monomial $y^\alpha z^\beta$ we associate the tuple
\begin{equation}\label{eq:order}
  \mathbb M_{\alpha,\beta}
  :=\bigl(|\alpha|,\ |\beta|,\ \beta,\ |\alpha|_{\mathrm{even}},\ \alpha\bigr).
\end{equation}
Using this we order the monomials by comparing these tuples lexicographically (reading left to right) and denote this order by
$\prec$, that is
\[
  y^\alpha z^\beta \prec y^{\alpha'}z^{\beta'}
  \quad\Longleftrightarrow\quad
  \mathbb M_{\alpha,\beta}<_{\mathrm{lex}}\mathbb M_{\alpha',\beta'}.
\]
This is a monomial order since the entries of the tuple are nonnegative
integers and are additive in the exponents. Observe that since
$|\alpha|=|\alpha|_{\mathrm{odd}}+|\alpha|_{\mathrm{even}}$,
for fixed $|\alpha|$ minimizing $|\alpha|_{\mathrm{even}}$ is equivalent
to maximizing $|\alpha|_{\mathrm{odd}}$.

\subsubsection{The first tangential coefficient}
We will prove the triangle bound in two steps. In this subsection we bound the
degree of a polynomial along the directions in $\Gamma_x$. Later we
pass to a limit to obtain a bound on the sum of the two exponents in each pair.

Let $0\ne s\in V_k$ with $\operatorname{in}(s)=y^\alpha z^\beta$
and put
\begin{equation}\label{eq:normal-degree-j}
  j:=|\alpha|.
\end{equation}
Then
\begin{equation}\ord_P(s)=j.\label{eq:ordP}\end{equation}
Indeed, by our choice of monomial order, the least total degree in the
$y$-variables occurring in the Taylor expansion of $s$ at $x$ is
$|\alpha|$, so $s$ vanishes along $P$ to order exactly $|\alpha|$
in an analytic neighborhood of $x$. As $P$ is irreducible, this
gives \eqref{eq:ordP}.

Using our local frame of $kH$, write the Taylor expansion of $s$ at $x$ as
\[
  s(y,z)=\sum_{\alpha',\beta'}c_{\alpha',\beta'}y^{\alpha'}z^{\beta'}.
\]
Keeping only the terms of normal degree $j=\ord_P(s)$, we obtain
\begin{equation}\label{eq:normal-degree-part}
  f(y,z):=\sum_{\substack{\alpha',\beta'\\|\alpha'|=j}}
       c_{\alpha',\beta'}y^{\alpha'}z^{\beta'}.
\end{equation}
Thus $f$ represents the leading normal form $\nu_j(s)$ near $x$. It is homogeneous of degree $j$ in $y$, with power series coefficients in $z$.  Recalling  $\operatorname{in}(s)=y^\alpha z^\beta$, we define $F$ to be
the coefficient of $z^\beta$ in $f$, i.e.
\begin{equation}\label{eq:definitionofF}
  F(y):=
       \sum_{|\alpha'|=j}c_{\alpha',\beta}y^{\alpha'}.
\end{equation}
By our chosen monomial ordering \eqref{eq:order}, $z^\beta$ is the first tangential monomial with
nonzero coefficient in $f$, ordered by total degree and then
lexicographically. In particular, $F\in\Sym^j V^*$ is nonzero and
has initial monomial $y^\alpha$.

\begin{lem}\label{lem:realise-tangential-coefficient}
With respect to our chosen local frame of $kH$, there exists a section
$s'\in H^0(X,\mathcal I_P^j(kH))$ whose leading normal form satisfies
\[
  \nu_j(s')(x)=F.
\]
\end{lem}
\begin{proof}
If $\beta=0$, we may take
$s'=s$. If $\beta\ne0$, then $\nu_j(s)(x)=0$. Let $\mathcal G$ be the image near $x$ of the morphism \eqref{eq:normal-evaluation}
\[
 H^0(X,\mathcal I_P^j(kH))\otimes\OO_P
 \longrightarrow \Sym^j N^*\otimes\OO_P(kH) 
\]
which over $z\in P$ is given by
$$s\mapsto \nu_j(s)(z).$$
By our choice of $x$, this morphism has constant rank on a neighborhood
of $x$, so $\mathcal G$ is a vector subbundle of $\Sym^j N^*\otimes\OO_P(kH)$
on that neighborhood. Let
\[
  \pi\colon \Sym^j N^*\otimes\OO_P(kH)
  \longrightarrow \bigl(\Sym^j N^*\otimes\OO_P(kH)\bigr)/\mathcal G
\]
be the quotient map.  Then $f(y,z)$ defined in \eqref{eq:normal-degree-part} represents  $\nu_j(s)$ near $x$, and so lies in $\mathcal G$ near $x$.  Thus we have 
$$\pi(z)f(y,z)=0.$$
This holds in a neighborhood of $x$, so we can extract coefficients of $z$.  Since $f$ has no terms of tangential
degree less than $|\beta|$, the coefficient of $z^\beta$ in $\pi(z)(f(y,z))$
 is $\pi(0)F$. Thus $\pi(0)F=0$ and so $F\in\mathcal G_x$.

By the definition of $\mathcal G$ and the constant rank condition, there is
a section $s'\in H^0(X,\mathcal I_P^j(kH))$ with $\nu_j(s')(x)=F$.
Since $F\ne0$, we have $\ord_P(s')=j$.
\end{proof}

We now use the uniform normal symbol lifting condition and the spanning curve condition of $(X,H,P)$ to prove the following:

\begin{prop}\label{prop:firsthalfoftrianglebound}
\begin{equation}\label{eq:direction}
        \partial_{\xi}^{\,k+1}F=0
        \text{ for every nonzero $\xi\in V$ with $[\xi]\in\Gamma_x$.}
\end{equation}
\end{prop}

\begin{proof}
By Lemma~\ref{lem:realise-tangential-coefficient}, choose
$s'\in H^0(X,\mathcal I_P^j(kH))$ with $\nu_j(s')(x)=F$.
We now use curves from the spanning curve condition (ii) to test $F$.  Let $\ell$ be a morphism as in
Definition~\ref{def:normal-tangent-direction} with nonzero normal
tangent vector $\xi$ at $0$.   Fix $\zeta\in V$, and suppose that
$Q(t)=F(\zeta+t\xi)$ is nonzero, say of degree $d$. Write
\[
  Q(t)=a_dt^d+\cdots+a_0,\qquad a_d\ne0.
\]
Put $r=j-d$. Then by homogeneity of $F$,
\[
  (\partial_\zeta^r F)(\xi)=r!\,a_d\ne0.
\]
By the uniform normal symbol lifting condition \textup{(i)} at $x$,
we can choose a global differential operator
\[
  D\colon\OO_X(kH)\longrightarrow\OO_X((k+m_0)H)
\]
of order at most $r$ such that, in our chosen local frame of $m_0H$,
the normal part of its symbol at $x$ is
\[
  \sigma_r(D)^{P,\perp}_x
  =\sigma_r(\partial_\zeta^r)
  =\zeta^r\in\operatorname{Sym}^r V.
\]
Since $\deg\ell^*H=2$, we may write
\[
  \psi:=\ell^*(Ds')\in H^0\bigl(\PP^1,\OO_{\PP^1}(2(k+m_0))\bigr).
\]
The operator $D$ lowers the order of vanishing along $P$ by at most
$r$, so
\[
  \ord_P(Ds')\ge j-r=d.
\]
Since $\ell(0),\ell(\infty)\in P$, it follows that $\psi$ vanishes
to order at least $d$ at both points. At $0$ the order is exactly $d$.
Indeed, only terms of $D$ with $r$ normal derivatives contribute in
normal degree $d$, so $\nu_d(Ds')(x)=\partial_\zeta^r F$.
As $\xi$ is the normal tangent vector of $\ell$ at $0$, the coefficient
of degree $d$ in the Taylor expansion of $\psi$ at $0$ is a nonzero
multiple of
\[
  \nu_d(Ds')(x)(\xi)=(\partial_\zeta^r F)(\xi)=r!\,a_d\ne0.
\]
Thus $\psi\ne0$ and we deduce
\[
  2d\le \ord_0(\psi)+\ord_\infty(\psi)
     \le 2(k+m_0).
\]

The following trick removes the term $m_0$.   Apply this same argument to $(s')^M$
for each $M\ge1$. Its leading normal form at $x$ is $F^M$, so the
polynomial along the same line $t\mapsto \zeta + t\xi$ is $Q(t)^M$, of degree $Md$.
By the uniform normal symbol lifting condition \textup{(i)}, we can
choose a global differential operator
\[
  D_M\colon\OO_X(MkH)\longrightarrow\OO_X((Mk+m_0)H)
\]
of order at most $Mj-Md=Mr$ with normal symbol $\zeta^{Mr}$ at $x$ (and $m_0$ is independent of $M$).  Thus $\psi_M:=\ell^*(D_M((s')^M))$
is nonzero and vanishes to order at least $Md$ at both $0$ and $\infty$.
Consequently
\[
  2Md\le \deg\Div(\psi_M)=2(Mk+m_0).
\]
Dividing by $2M$ and letting $M\to\infty$ gives $d\le k$.

We have thus shown that for every $\zeta\in V$, the polynomial
\[
  Q(t)=F(\zeta+t\xi)
\]
is either identically zero or of degree at most $k$. In either case,
\[
  (\partial_\xi^{\,k+1}F)(\zeta)
  =\left.\frac{d^{k+1}}{dt^{k+1}}F(\zeta+t\xi)\right|_{t=0}=0.
\]
Since $\zeta$ was arbitrary, we conclude that $\partial_\xi^{\,k+1}F=0$
for every nonzero $\xi\in V$ such that $[\xi]$ is the normal tangent
direction at $0$ of a morphism $\ell$ as in Definition~\ref{def:normal-tangent-direction}.
This condition is given by homogeneous
polynomial equations in $\xi$, so it holds on the Zariski closure
of the normal tangent directions, hence on the curve $\Gamma_x$ as required.
\end{proof}

\subsubsection{The triangle bound for a pair of exponents}
We are now ready to prove \textup{(1)} from Proposition~\ref{prop:geometric-exponents}.

\begin{prop}[Triangle bound]\label{prop:triangle-bound}
Let $0\ne s\in V_k$ and write
\[
  \operatorname{in}(s)=y^\alpha z^\beta
\]
with respect to the monomial order defined in \eqref{eq:order}. Then
\begin{equation}\label{eq:pairs}
  \alpha_{2i-1}+\alpha_{2i}\le k\text{ for every }1\le i\le h.
\end{equation}
\end{prop}

\begin{proof}[Proof of Proposition~\ref{prop:triangle-bound}]

Suppose we knew that for a fixed $i$, the identity $\partial_\xi^{k+1}F=0$ held for all directions
$\xi\in\operatorname{Span}\{p_i,q_i\}$. Recall that we chose our coordinates so that
\[
  p_i=\frac{\partial}{\partial y_{2i-1}},
  \qquad q_i=\frac{\partial}{\partial y_{2i}}.
\]
Taking $\xi=p_i+\lambda q_i$,
our assumption gives
\[
  \left(\frac{\partial}{\partial y_{2i-1}}
  +\lambda\frac{\partial}{\partial y_{2i}}\right)^{k+1}F=0
  \qquad\text{for every }\lambda\in\CC.
\]
Expanding by the binomial theorem and comparing coefficients of
$\lambda$ we deduce
\[
  \frac{\partial^{k+1}F}{\partial y_{2i-1}^a\partial y_{2i}^b}=0
  \qquad\text{whenever }a+b=k+1.
\]
This means that every monomial appearing in $F$ has total degree at most $k$ in the two variables $y_{2i-1},y_{2i}$. 
Since $y^\alpha$ occurs in $F$, we conclude that $\alpha_{2i-1}+\alpha_{2i}\le k.$

For the full proof, let $F$ be as in \eqref{eq:definitionofF}. By
Proposition~\ref{prop:firsthalfoftrianglebound}, we have
\[
  \partial_\xi^{\,k+1}F=0
  \text{ for every nonzero $\xi\in V$ with $[\xi]\in\Gamma_x$.}
\]
The idea is to pass to a limiting polynomial $F_0$ that still contains
$y^\alpha$ and satisfies the identity in every direction $p_i+\lambda q_i$.

Let $g_t:V\to V$ be the linear map on $V$ with $g_t(p_i) = tp_i$ and $g_t(q_i)=q_i$ for every $i$. Let $M$ be the largest value of $|\alpha'|_{\mathrm{odd}}$
among the monomials $y^{\alpha'}$ of $F$. The limit
\[
          F_0(y):=\lim_{t\to0}t^M F(g_t^{-1}y)
\]
exists and is obtained by retaining precisely those monomials for which \(|\alpha'|_{\mathrm{odd}}=M\). By the fourth entry of our chosen monomial order in \eqref{eq:order}, we have $|\alpha|_{\mathrm{odd}}=M$.
Hence the initial term of $F_0$ is equal to the initial term of $F$.

For $t\ne0$ and $[\xi]\in\Gamma_x$, the chain rule gives
\begin{equation}\label{eq:rescaled-direction}
  \partial_{g_t\xi}^{\,k+1}\bigl(t^M F(g_t^{-1}y)\bigr)
       =t^M(\partial_\xi^{\,k+1}F)(g_t^{-1}y)=0.
\end{equation}
Fix $i$. We claim that
\[
  \partial_{p_i+\lambda q_i}^{\,k+1}F_0=0
  \qquad\text{for every }\lambda\in\CC.
\]
To see this, recall from \S\ref{s:normal-coordinates} that 
\[
  \xi_i(s)=p_i+s q_i+O(s^2).
\]
Taking $s=t\lambda$, we obtain
\[
  t^{-1}g_t\xi_i(t\lambda)
  =t^{-1}\bigl(tp_i+t\lambda q_i+O(t^2)\bigr)
  \longrightarrow p_i+\lambda q_i \text{ as } t\to 0.
\]
Since \eqref{eq:rescaled-direction} is homogeneous of degree $k+1$
in the direction of differentiation, we have
\[
  \partial_{t^{-1}g_t\xi_i(t\lambda)}^{\,k+1}
  \bigl(t^M F(g_t^{-1}y)\bigr)=0 \text{ for all small } t\neq 0.
\]
 Taking the limit as $t\to0$
proves the claim.

Now applying the argument at the start of this proof to $F_0$,
we see that every monomial of $F_0$ has total degree at most $k$ in
$y_{2i-1},y_{2i}$. Since $y^\alpha$ occurs in $F_0$, this gives
$\alpha_{2i-1}+\alpha_{2i}\le k$, as required.
\end{proof}

\Needspace{10\baselineskip}
\subsubsection{Lowering the normal exponents}
We now prove \textup{(2)} of Proposition~\ref{prop:geometric-exponents}.

\begin{prop}[Lowering the normal exponents]\label{prop:lowering-normal-exponents}
For the fixed integer $m_0$ chosen in \S\ref{s:normal-coordinates}, we have
\[
  \widehat A_k\subseteq A_{k+m_0}\text{ for every }k\ge1.
\]
That is, for every $k\ge1$,
\begin{equation}\label{eq:deriv}
 (\alpha,\beta)\in A_k,\quad 0\le\rho\le\alpha
       \quad\Longrightarrow\quad(\alpha-\rho,\beta)\in A_{k+m_0}.
\end{equation}
\end{prop}

\begin{proof}
Fix $(\alpha,\beta)\in A_k$ and $0\le\rho\le\alpha$.
Choose $s\in V_k$ with $\operatorname{in}(s)=y^\alpha z^\beta$,
set $r=|\rho|$, $j=|\alpha|$, and retain the notation $f$ and $F$ from
 \eqref{eq:normal-degree-part} and
\eqref{eq:definitionofF} respectively.

By \textup{(i)} we can choose a differential operator
\[
  D\colon\OO_X(kH)\longrightarrow\OO_X((k+m_0)H)
\]
of order $r$ whose principal symbol at $x$ has the same normal part as
the symbol of $\partial_y^\rho:=\prod_{i=1}^{2h}(\partial/\partial y_i)^{\rho_i}$.

We claim 
$$\operatorname{in}(Ds)=y^{\alpha-\rho}z^\beta$$
which proves \eqref{eq:deriv}. (We remark that this also covers the case $\rho=0$, at which point $D$ is multiplication by a section of $m_0H$ nonvanishing at $x$.)

To prove this claim write, in our coordinates and frame, 
\[
 D=\sum_{|\tau|+|\mu|\le r}
       u_{\tau,\mu}(y,z)\,\partial_y^\tau\partial_z^\mu .
\]
Our choice of the normal part of the principal symbol of $D$ at $x$
says that
\begin{equation}\label{eq:normal-symbol-coefficients}
  u_{\rho,0}(0,0)=1,\qquad u_{\tau,0}(0,0)=0
  \quad\text{for all $\tau\ne\rho$ with $|\tau|=r$.}
\end{equation}

We now compute the part of $Ds$ of normal degree $j-r$.
Since the expansion of $s$ starts in normal degree $j=|\alpha|\ge r$,
the expansion of $Ds$ starts in normal degree at least $j-r$.
For a term to contribute in degree exactly $j-r$, it must use an
input of degree $j$, differentiate $r$ times in the normal variables
and use the part of its coefficient of normal degree zero. Thus the
part of $Ds$ of normal degree $j-r$ is
\[
  g(y,z):=\sum_{|\tau|=r}u_{\tau,0}(0,z)\,\partial_y^\tau f(y,z)
\]
(indeed every term involving a tangential derivative or fewer than $r$
normal derivatives has larger normal degree).

It remains to show that the initial monomial of $g(y,z)$ is
$y^{\alpha-\rho}z^\beta$.  Recall that the first tangential monomial in $f(y,z)$ is $z^\beta$,
with coefficient $F(y)$. Since differentiation in the normal variables
leaves the tangential exponents unchanged,
and multiplication by a nonconstant monomial in $z$ increases the
total tangential degree, no tangential monomial preceding $z^\beta$
can occur in $g(y,z)$. Moreover, the coefficient of $z^\beta$ in
$g(y,z)$ is
\[
  \sum_{|\tau|=r}u_{\tau,0}(0,0)\,\partial_y^\tau F
  =\partial_y^\rho F,
\]
where the equality follows from \eqref{eq:normal-symbol-coefficients}.

Now recall that $\operatorname{in}(F)=y^\alpha$. Since $\rho\le\alpha$,
this monomial survives differentiation by $\partial_y^\rho$. Hence
\[
  \operatorname{in}(\partial_y^\rho F)=y^{\alpha-\rho}.
\]
Consequently,
\[
  \operatorname{in}(Ds)=\operatorname{in}(g)
  =y^{\alpha-\rho}z^\beta,
\]
as claimed. Since $Ds\in V_{k+m_0}$, this proves that
\[
  (\alpha-\rho,\beta)\in A_{k+m_0},
\]
completing the proof.
\end{proof}

\subsubsection{Growth of the sets of exponents}\label{s:exponent-growth}
\begin{proof}[Conclusion of the proof of Proposition~\ref{prop:geometric-exponents}]
We have proved \textup{(1)} in Proposition~\ref{prop:triangle-bound} and
\textup{(2)} in Proposition~\ref{prop:lowering-normal-exponents}.
To prove \textup{(3)}, we first show that $|A_k|=N_k$ for every
$k\ge1$. The monomial order induces a filtration of $V_k$ given by
\[
 \mathcal F_{\succeq m}V_k
   =\{s\in V_k\setminus\{0\}:\operatorname{in}(s)\succeq m\}\cup\{0\}.
\]
Taking the coefficient of $m$ identifies each nonzero successive
quotient with $\CC$. These quotients are indexed by the monomials
$y^\alpha z^\beta$ with $(\alpha,\beta)\in A_k$. Summing their
dimensions gives $|A_k|=\dim V_k=N_k$. 
So
\[
          |A_k|=h^0(X,kH)\sim\frac{H^n}{n!}k^n
\]
giving (3).

The statement \textup{(4)} follows from the claim that
\[
       |B_k|\le h^0\bigl(P,(k+m_0)H|_P\bigr)=O(k^p).
\]
To see this, take $\beta\in B_k$ and choose $\alpha$ with
$(\alpha,\beta)\in A_k$. Lowering all the normal exponents to zero
in \textup{(2)} gives $(0,\beta)\in A_{k+m_0}$. Thus we can choose
a section $s_\beta\in H^0(X,(k+m_0)H)$ with
$\operatorname{in}(s_\beta)=z^\beta$. Restricting to $P$ amounts to
setting $y=0$, so $z^\beta$ is still the initial monomial of
$s_\beta|_P$ in the induced order on the $z$ variables.  Thus the restrictions $s_\beta|_P$ to $P$ are linearly independent, which proves the claim.
\end{proof}
\subsection{Counting lattice points}\label{s:lattice-counting}

We now give a self-contained combinatorial argument. Group the first
$2h$ coordinates into pairs. The idea is to bound the mean of one
coordinate in a pair by counting along rows, and then to obtain a
strict improvement by showing that the other coordinate is large
on a positive proportion of the points.
\begin{prop}[Counting lattice points]\label{prop:lattice-counting}
Let $p\ge0$ and $h\ge1$ be integers and put $n=p+2h$. For each
integer $k\ge1$ let
\[
           A_k\subseteq\ZZ_{\ge0}^{2h}\times\ZZ_{\ge0}^p
\]
be a finite set. Write its points as $(\alpha,\beta)$ and define
\[
\begin{aligned}
 B_k&=\{\beta:(\alpha,\beta)\in A_k\text{ for some }\alpha\},\\
 \widehat A_k&=\{(\gamma,\beta):0\le\gamma\le\alpha
                  \text{ for some }(\alpha,\beta)\in A_k\}.
\end{aligned}
\]
Suppose that the following four conditions hold.
\begin{enumerate}
\item[\textup{(1)}] For every $k\ge1$ and $(\alpha,\beta)\in A_k$,
\[
        \alpha_{2j-1}+\alpha_{2j}\le k\qquad(1\le j\le h).
\]
\item[\textup{(2)}] There is an integer $m_0\ge1$ such that
$\widehat A_k\subseteq A_{k+m_0}$ for every $k\ge1$.
\item[\textup{(3)}] We have $|A_k|\sim Ck^n$ for some $C>0$.
\item[\textup{(4)}] We have $|B_k|=O(k^p)$.
\end{enumerate}
Then there exist a rational number $0<\delta<1/2$ and an integer
$k_0\ge1$ such that for every $k\ge k_0$ the set $A_k$ is nonempty
and
\[
       \frac{1}{|A_k|}\sum_{(\alpha,\beta)\in A_k}\alpha_i
       \le \left(\frac12-\delta\right)k
       \text{ for } i=1,\ldots,2h.
\]
\end{prop}

\begin{proof}[Proof of Proposition~\ref{prop:lattice-counting}]
Group the entries of $\alpha$ into pairs
\[
  (\alpha_1,\alpha_2),\quad(\alpha_3,\alpha_4),\quad\ldots,\quad
  (\alpha_{2h-1},\alpha_{2h}).
\]
Fix an odd index $i$ and put $a=\alpha_i$ and $b=\alpha_{i+1}$.
Since interchanging the two entries of a pair preserves the hypotheses,
it suffices to prove the desired bound for the mean of $a$. By \textup{(1)} we have
$a+b\le k$ on $A_k$, and hence also on $\widehat A_k$.

By a \emph{row} of $\widehat A_k$ we mean a nonempty set of the form
\[
 R_{\alpha,\beta}
 :=\left\{(\alpha',\beta)\in\widehat A_k:
 \alpha'_j=\alpha_j\text{ for all }j\neq i\right\}.
\]
Note in particular, $b=\alpha_{i+1}$ is constant along each row. 

Let \(M\) be the largest value of \(a\) occurring in a nonempty row. Since \(\widehat A_k\) is downward closed, the possible values of \(a\) in this row are precisely \(0,1,\ldots,M\). Thus the mean of $a$ in this row is $M/2\le(k-b)/2$. Since $b$ is
constant on the row, the mean of $2a+b$ in this row is at most $k$. 

Summing
over the rows
\[
       2\sum_{A_k}a+\sum_{A_k}b
        \le \sum_{\widehat A_k}(2a+b)\le k|\widehat A_k|,
\]
where each sum is over each point of the indicated set once.  Thus
\begin{equation}\label{eq:row-mean}
 \frac{1}{k|A_k|}\sum_{A_k}a
 \le \frac{|\widehat A_k|}{2|A_k|}
       -\frac{1}{2k|A_k|}\sum_{A_k}b .
\end{equation}
By \textup{(2)} and \textup{(3)},
\[
       1\le\frac{|\widehat A_k|}{|A_k|}
         \le\frac{|A_{k+m_0}|}{|A_k|}\longrightarrow 1 \text{ as }k\to\infty.
\]
Thus the first term on the right of \eqref{eq:row-mean} tends to
$1/2$. To improve on this $1/2$ we show that the mean of
$b$ is bounded from below by a fixed positive multiple of $k$.

By \textup{(4)} there is a constant $D>0$ such that
$|B_k|\le Dk^p$ for all sufficiently large $k$. Fix $0<\epsilon<1$.
We count the points of $A_k$ for which $b<\epsilon k$. There are
at most $Dk^p$ choices for $\beta$ and $\lceil\epsilon k\rceil$
choices for $b$. Each of the remaining $2h-1$ coordinates of
$\alpha$ lies between $0$ and $k$ by \textup{(1)}. Hence
\[
 \#\{(\alpha,\beta)\in A_k:\alpha_{i+1}<\epsilon k\}
 \le Dk^p\lceil\epsilon k\rceil(k+1)^{2h-1}.
\]
Dividing by $|A_k|\sim Ck^{p+2h}$, we obtain
\[
 \limsup_{k\to\infty}
 \frac{\#\{(\alpha,\beta)\in A_k:\alpha_{i+1}<\epsilon k\}}{|A_k|}
 \le \frac{D\epsilon}{C}.
\]
Choose $\epsilon$ rational and sufficiently small that
$D\epsilon/C<1/2$. For all sufficiently large $k$, at least half
the points of $A_k$ then have $b\ge\epsilon k$. Consequently
\[
       \frac{1}{k|A_k|}\sum_{A_k}b\ge\frac{\epsilon}{2}.
\]
Substituting in \eqref{eq:row-mean} gives
\[
       \limsup_{k\to\infty}\frac{1}{k|A_k|}\sum_{A_k}a
             \le\frac12-\frac{\epsilon}{4}.
\]
We may therefore take $\delta=\epsilon/8$. The choice of $\epsilon$
is independent of $i$, and there are only $2h$ indices, so a single
$k_0$ works for all of them.
\end{proof}

\begin{proof}[Proof of Proposition~\ref{prop:monomial-estimate}]
Choose the point, coordinates and monomial order constructed in
Proposition~\ref{prop:geometric-exponents}. The sets $A_k$ satisfy
all four hypotheses of Proposition~\ref{prop:lattice-counting}, and
$|A_k|=N_k$ by \S\ref{s:exponent-growth}. This gives the desired
estimate.
\end{proof}

\subsection{Completion of the proof of Theorem~\ref{thm:normal-directions}}\label{s:general-valuations}

As discussed in \S~\ref{s:monomial-valuations}, Proposition~\ref{prop:monomial-estimate} is enough to prove Theorem~\ref{thm:normal-directions} for the case of monomial valuations. We now prove that the same estimate suffices for every divisorial valuation whose center contains $P$.

\subsubsection{A local criterion for log canonicity}\label{s:rescaling}
The following proposition is local on $X$ and holds in arbitrary
codimension. It relies on semicontinuity of log canonical thresholds, and uses neither hypothesis of Theorem~\ref{thm:normal-directions}.

\begin{prop}\label{prop:local-monomial}
Let $X$ be smooth, let $P\subsetneq X$ be smooth and irreducible, and
choose coordinates $y_1,\ldots,y_r,z_1,\ldots,z_p$ at a point $x\in P$ such that $P$ is locally defined by $y=0$.

Let $0\ne f\in\OO_{X,x}$, and suppose that for some strictly positive
integral weights on the coordinates, the Taylor expansion of $f$
has a unique term of least weight, say $Cy^\alpha z^\beta$.
If $q\in\QQ_{>0}$ satisfies
\[
                      q\alpha_j\le1 \text{ for }j=1,\ldots,r,
\]
then $(X,q\Div(f))$ is log canonical at the generic point of $P$,
where the divisor is taken on a neighborhood of $x$ on which $f$
is regular. 

In particular, for every divisorial valuation $w$ with
$P\subseteq c_X(w)$ we have
\begin{equation}\label{eq:local-monomial-bound}
              w(f)\le \left(\max_{1\le j\le r}\alpha_j\right) A_X(w).
\end{equation}
\end{prop}

\begin{proof}
If $\alpha=0$, then $f|_P$ is not identically zero, so the conclusion
is immediate. We may therefore assume that $\max_j\alpha_j>0$.

Let $\omega'_j$ and $\omega_i$ be the weights of $y_j$ and $z_i$,
respectively, and put $m=\omega'\cdot\alpha+\omega\cdot\beta$.
Fix $c\in(\CC^*)^p$.  Consider
\[
             f_t(y,z):=t^{-m}f(t^{\omega'}y,t^\omega z).
\]
By the hypothesis on the Taylor expansion, 
$f_t$ converges locally uniformly near $(0,c)$ to
$f_0(y,z)=Cy^\alpha z^\beta$ as $t$ tends to zero.

For small $t\ne0$ the rescaling is a local isomorphism taking
$(0,c)$ to $(0,t^\omega c)\in P$. The log canonical threshold of
$f$ at this point is at most its threshold at the generic point
$\eta_P$ of $P$. Thus by lower semicontinuity of log canonical
thresholds \cite[Main Theorem~0.2(3)]{DK},
\[
\begin{aligned}
 \operatorname{lct}_{\eta_P}(f)
 &\ge \liminf_{t\to0}\operatorname{lct}_{(0,c)}(f_t)\\
 &\ge \operatorname{lct}_{(0,c)}(f_0)
  = \frac{1}{\max_j\alpha_j}\ge q.
\end{aligned}
\]
The equality holds because $z^\beta$ is a unit at $(0,c)$.  This proves the first statement.

The second statement clearly holds if $w(f)=0$.  For $w(f)>0$ we use the valuative characterization of the log canonical threshold
\cite[proof of Proposition~11.11(1)]{Fu}. Since $\eta_P\in c_X(w)$ if and only if
$P\subseteq c_X(w)$, we have
\[
  \operatorname{lct}_{\eta_P}(f)
  =\inf_{\substack{P\subseteq c_X(w)\\ w(f)>0}}
    \frac{A_X(w)}{w(f)},
\]
where the infimum is over divisorial valuations $w$ over $X$.
Thus for every such $w$ we have
\[
  \frac{A_X(w)}{w(f)}
  \ge \operatorname{lct}_{\eta_P}(f)
  \ge \frac{1}{\max_j\alpha_j}.
\]
Rearranging gives \eqref{eq:local-monomial-bound}.
\end{proof}

The connection between such weights and our monomial order is made through the following statement.

\begin{lem}\label{lem:initial-monomial-weights}
Let $f$ be a nonzero formal power series in $y_1,\ldots,y_{2h},z_1,\ldots,z_p$
and let $\operatorname{in}(f)=y^{\alpha^*}z^{\beta^*}$ with respect to
the monomial order \eqref{eq:order}. Then there exist strictly positive
integral weights on the variables for which $\operatorname{in}(f)$ is
the unique monomial of least weight occurring in $f$.
\end{lem}

\begin{proof}
Recall from \eqref{eq:order} that
\[
  \mathbb M_{\alpha,\beta}
  =\bigl(|\alpha|,\ |\beta|,\ \beta,\ |\alpha|_{\mathrm{even}},\ \alpha\bigr).
\]
Expanding the multi-indices into individual entries, we write
\[
  \mathbb M_{\alpha,\beta}=(d_1,\ldots,d_L),\qquad L:=2h+p+3.
\]
Choose an integer $B\ge2$ such that
\[
 B>\max\bigl\{\alpha_1^*,\ldots,\alpha_{2h}^*,\,
              \beta_1^*,\ldots,\beta_p^*,\,|\alpha^*|,\,|\beta^*|\bigr\}.
\]
So every entry of the tuple $\mathbb M_{\alpha^*,\beta^*}$ is strictly
less than $B$. We assign the following positive integral weights to the
coordinates $y_i$ for $1\le i\le 2h$ and $z_j$ for $1\le j\le p$.
\[
\begin{aligned}
 \operatorname{wt}(y_i)&:=
 \begin{cases}
 B^{2h+p+2}+B^{2h-i}, & i\text{ odd},\\
 B^{2h+p+2}+B^{2h}+B^{2h-i}, & i\text{ even},
 \end{cases}\\[4pt]
 \operatorname{wt}(z_j)&:=B^{2h+p+1}+B^{2h+p+1-j}.
\end{aligned}
\]
The resulting weight of a monomial is
\[
             \operatorname{wt}(y^\alpha z^\beta)
                      =\sum_{j=1}^L d_j B^{L-j}.
\]
Let $(d_1^*,\ldots,d_L^*)$ be the tuple associated to
$\operatorname{in}(f)$, and let $(d_1,\ldots,d_L)$ be the tuple
associated to any other monomial occurring in $f$. Let $j$ be the first
index for which $d_j\ne d_j^*$. By the definition of the lexicographic
order, $d_j>d_j^*$. Hence
\[
 (d_j-d_j^*)B^{L-j}\ge B^{L-j}.
\]
On the other hand, since $d_i^*<B$ for every $i$, we have
\[
 \sum_{i=j+1}^L d_i^*B^{L-i}\le B^{L-j}-1.
\]
Thus any other monomial in $f$ has strictly greater weight than
$\operatorname{in}(f)$.
\end{proof}

\begin{remark}
The previous lemma actually applies to any monomial order.  Indeed, by Dickson's lemma \cite[Lemma~2.3.3]{Boehm}, only finitely many
monomials occurring in $f$ are minimal under divisibility. These include
$\operatorname{in}(f)$. By \cite[Proposition~2.3.15]{Boehm}, we can choose
positive integral weights inducing the given order on this finite set. Every other monomial occurring in $f$ is a proper multiple of one of these
and hence has strictly greater weight.
\end{remark}

\begin{lem}\label{l:adapted-basis}
Fix a monomial order and let $k\ge1$ with $N_k>0$.
For every divisorial valuation $w$ over $X$ there is a basis
$\mathcal B=\{s_{\alpha,\beta}:(\alpha,\beta)\in A_k\}$ of $V_k$
adapted to the vanishing filtration of $w$ such that
$\operatorname{in}(s_{\alpha,\beta})=y^\alpha z^\beta$ and
\[
 S_{k,H}(w)=\frac{1}{kN_k}\sum_{s\in\mathcal B}w(s).
\]
\end{lem}
\begin{proof}
This is well-known and standard.  In \cite[Lemma~3.1]{AZ} it is shown that there is a basis
$\mathcal B$ simultaneously adapted to the monomial filtration
of \S\ref{s:exponent-growth} and
the vanishing filtration of $w$. Thus each filtration subspace is
spanned by the basis elements it contains. For the first filtration
this gives exactly one basis element $s_{\alpha,\beta}$ with initial
monomial $y^\alpha z^\beta$ for each $(\alpha,\beta)\in A_k$.
Compatibility with the second filtration maximizes the number of
basis elements with $w(s)\ge t$ for every $t$, and hence also the
sum of their values. Thus
\[
 S_{k,H}(w)=\frac{1}{kN_k}\sum_{s\in\mathcal B}w(s). \qedhere
\]
\end{proof}

\begin{proof}[Conclusion of the proof of Theorem~\ref{thm:normal-directions}]
We continue to use the point $x$, local coordinates and monomial order \eqref{eq:order} from the proof
of Proposition~\ref{prop:geometric-exponents}, and the constants
$\delta,k_0$ given by Proposition~\ref{prop:lattice-counting}.

Fix $k\ge k_0$ and a
divisorial valuation $w$ with $P\subseteq c_X(w)$. Choose a basis
$\mathcal B$ adapted to $w$ with distinct initial monomials by
Lemma~\ref{l:adapted-basis}. Let $f$ be the product of all the
sections in $\mathcal B$ in our local frame. Thus the basis divisor is locally
$\frac1{kN_k}\Div(f)$.

Since $x\in P\subseteq c_X(w)$ the frame
is defined on an open subset of the center, so
\[
            w(f)=\sum_{s\in\mathcal B}w(s)=kN_k S_{k,H}(w).
\]
Since our monomial order is preserved by multiplication,
\[
 \operatorname{in}(f)=\prod_{s\in\mathcal B}\operatorname{in}(s)
     =y^{\alpha^*}z^{\beta^*},\text{ where }
 (\alpha^*,\beta^*):=\sum_{(\alpha,\beta)\in A_k}(\alpha,\beta).
\]

By Lemma~\ref{lem:initial-monomial-weights}, we can choose positive
integral weights on the coordinates for which $\operatorname{in}(f)$
is the unique monomial of least weight in $f$.
We can then apply Proposition~\ref{prop:local-monomial}
to \(f\) and the Key Estimate from Proposition~\ref{prop:monomial-estimate}
to obtain
\[
 S_{k,H}(w)=\frac{w(f)}{kN_k}
 \le \left(\max_i\frac{\alpha_i^*}{kN_k}\right)A_X(w)
 \le \left(\frac12-\delta\right) A_X(w).
\]
The constants $\delta$ and $k_0$ are independent of $w$ which completes the proof.
\end{proof}

\section{Proof of K-stability}\label{s:stability}

We return to $X=SU_C(2,L)$ with its theta class $H$. Each fixed
Prym $P=P_a$ is smooth and irreducible of codimension $2h$ by
Lemma~\ref{l:prym-geometry}. Theorem~\ref{p:op}
and Theorem~\ref{thm:prym-spanning-curve} verify hypotheses \textup{(i)}
and \textup{(ii)} of Theorem~\ref{thm:normal-directions} at every
point of $P$.

Let $\delta_P$ and $k_P$ be the constants supplied by
Theorem~\ref{thm:normal-directions} for $P$. Since there are only
finitely many fixed Pryms, we may take
$\delta=\min_P\delta_P>0$ and $k_0=\max_P k_P$. Put $\gamma=1-2\delta<1$.
If the center of a divisorial valuation $w$ over $X$ contains a fixed
Prym, then for every $\ell\ge k_0$ we have
\begin{equation}\label{eq:localgoal}
 S_{\ell,-K_X}(w)=2S_{2\ell,H}(w)
       \le \gamma A_X(w).
\end{equation}
Here the equality follows from $-K_X=2H$ and the inequality is
Theorem~\ref{thm:normal-directions} at level $2\ell$.

\begin{proof}[Proof of Theorem~\ref{thm:main}]
Let $E$ be a $G$-invariant special prime divisor over $X$ and put
$v=\ord_E$. By Proposition~\ref{prop:prym-centre}, there is a nonzero
$a\in G$ such that $P_a\subseteq c_X(v)$. Applying
\eqref{eq:localgoal} to $w=v$ and passing to the limit gives
\[
 S_{-K_X}(v)=\lim_{k\to\infty} S_{k,-K_X}(v)
        \le \gamma A_X(v)<A_X(v),
\]
where the last inequality follows from $\gamma<1$ and the positivity
of log discrepancies on the smooth variety $X$.

For a prime divisor $E$ over $X$, set
\[
 \beta_X(E):=A_X(\ord_E)-S_{-K_X}(\ord_E).
\]
Thus $\beta_X(E)>0$ for every $G$-invariant special prime divisor
$E$ over $X$. In particular, $\beta_X(E)\ge 0$ for all such $E$, so
$X$ is K-semistable by \cite[Theorem~2.7]{ADL}. Since the finite group
$G$ is reductive, we can now apply \cite[Proposition~2.8]{ADL}.
If K-polystability failed, there would be a $G$-invariant special
prime divisor $E$ with $\beta_X(E)=0$, contradicting the strict positivity just proved.
Hence $X$ is K-polystable. Since $\operatorname{Aut}(X)$ is finite by
\cite{NR75}, $X$ is K-stable.
\end{proof}

\raggedbottom

\end{document}